\documentclass[10pt, reqno]{amsart}
 
\usepackage[margin=1in]{geometry} 
\usepackage{caption, subcaption, tikz, quiver}
\usepackage{amsmath,amssymb,bbm,mathrsfs,etoolbox,graphicx,wrapfig}
\usepackage{xcolor}
\usepackage[
backend=biber,
style=alphabetic,
sorting=ynt
]{biblatex}
\usepackage{amsthm}
\usepackage{thmtools}
\usepackage[hypertexnames=false]{hyperref}
\usepackage{cleveref}
\allowdisplaybreaks

\newcommand{\R}{\mathbb{R}}
\newcommand{\C}{\mathbb{C}}
\newcommand{\Q}{\mathbb{Q}}
\newcommand{\N}{\mathbb{N}}
\newcommand{\Z}{\mathbb{Z}}
\newcommand{\scrO}{\mathscr{O}}

\DeclareMathOperator{\sstar}{star}
\DeclareMathOperator{\Hom}{Hom}

\DeclareMathOperator{\shfHom}{\mathscr{H}\! \mathit{om}}

\renewcommand{\Re}{\mathrm{Re}}

\newcommand{\Crefpart}[2]{%
  \nameCref{#1}~\hyperref[#2]{\labelcref*{#1}(\ref*{#2})}%
}

\declaretheorem[numberwithin=section]{theorem}
\declaretheorem[sibling=theorem]{proposition}
\declaretheorem[sibling=theorem]{lemma}
\declaretheorem[sibling=theorem]{corollary}

\declaretheorem[sibling=theorem, style=definition, qed=$\blacklozenge$]{definition}

\declaretheorem[sibling=theorem, style=definition, qed=$\blacklozenge$]{example}
\declaretheorem[sibling=theorem, style=remark, qed=$\blacklozenge$]{remark}
\declaretheorem[sibling=theorem, style=definition, qed=$\blacklozenge$]{construction}

\newtheorem*{hopetheorem*}{Problem}

\Crefname{appendix}{Section}{Sections}
\crefname{appendix}{\S}{\S~\S}
\crefname{equation}{}{}

\title{Stokes Diagrams from Legendrian links}
\author{Kaveh Sayeh}
\address{University of California Davis, Dept.~of Mathematics, USA}
\email{kwsayeh@ucdavis.edu}

\begin{document}

\begin{abstract}
    We describe a correspondence between the category of Stokes filtered local systems associated to a Riemann surface $X$ with marked points $D$ and irregular class $\mathscr{T}$, and the microlocal sheaf category associated to the Legendrian link obtained by regarding a \textit{Stokes diagram} of $\mathscr{T}$ as a front diagram. This correspondence has been described previously; we construct the functor formalizing this correspondence, verify its properties, and make clear the choices involved in its construction. With a view towards removing these choices, we also prove a theorem providing a canonical way of obtaining a Legendrian from a meromorphic connection, and show that the connection's Stokes diagram can be recovered from this Legendrian.
\end{abstract}
\maketitle

\section{Introduction}
This paper studies a relation between the categories appearing in the irregular Riemann--Hilbert correspondence for Riemann surfaces, as defined by \autocite{DeligneMalgrangeConnToSFLS}, and the microlocal sheaf category associated to a Legendrian link. This relation is centered around Stokes diagrams, which diagrammatically encode the growth rate of a meromorphic connection's horizontal sections. We have two main results:

\begin{enumerate}
    \item First, given a Stokes diagram for an irregular class $\mathscr{T}$ and a Riemann surface with marked points $(X, D)$, we construct a functor from the associated category of Stokes filtered local systems $\mathcal{C}_B(\mathscr{T})$ to a microlocal sheaf category. We obtain the Legendrian link defining this category by regarding the Stokes diagram as a front diagram for a Legendrian link $\Lambda$. Such a functor has already appeared in the literature (see e.g.~ \autocites[\S~3.3]{STWZ}{casals2025spectralnetworksbettilagrangians}{Su_2025}) and our primary contribution is to establish some of its properties, and clarify what choices are involved in its construction. We also distinguish between two notions of Stokes diagram, the stronger of which cannot be realized for some $\mathscr{T}$.

    \item Second, given a Riemann surface $X$ with a set of marked points $D$, we construct a contact manifold $C_r$ for each $r\in\Q_{>0}$. For each locally free $\scrO_X(\ast D)$-module $\mathscr{M}$ equipped with a connection $\nabla$, we construct a Legendrian link $\Lambda_r(\mathscr{M}, \nabla)$ in each $C_r$ so that the Stokes diagram is recovered as a projection of this link. The contact manifold is independent of $(\mathscr{M}, \nabla)$; only the Legendrian link depends on this data.\\
    \noindent This construction uses the $r$-characteristic variety (see~\autocite{Laurent,Sabbahlong}) as a starting point.
    We also establish that the contact manifolds $C_r$ are all contactomorphic to the unit cotangent bundle of an open annulus, and investigate properties of the Legendrian links we have obtained.
\end{enumerate}

\subsection{Scientific context}\label{sec:Context}
The Riemann--Hilbert correspondence began as a classical problem posed by Hilbert, who asked whether a differential equation with regular singularities can be found having prescribed singular points and monodromy. In its modern form, it is viewed as an equivalence between two categories: one generalizing the notion of ``differential equation with regular singularities'', known as the \textbf{de Rham category}, and another generalizing the notion of monodromy, known as the \textbf{Betti category}. For our purposes, we take as standard the following equivalence shown in \autocite{DeligneConnToLocSys}:
\[
\left\{
  \begin{tabular}{@{} c @{}}
    Locally free $\mathscr{O}_X(\ast D)$-modules\\
    equipped with a regular flat connection 
  \end{tabular}
\right\}
\;
\longleftrightarrow
\;
\left\{
  \begin{tabular}{@{} c @{}}
    Local systems on $\widetilde{X}(D)$
  \end{tabular}
\right\}
\]
where $X$ denotes a complex manifold, $D \subseteq X$ is a hypersurface, and $\widetilde{X}(D)$ denotes the real oriented blowup of $X$ around $D$, a real manifold with boundary whose interior is diffeomorphic to $X \setminus D$ and whose boundary is diffeomorphic to $(N_D X \setminus D)/ \R_{>0}$.

The classification becomes more complicated when the adjective ``regular'' is removed from the left-hand side. In this case, monodromy is no longer sufficient to describe the behavior of solutions. We also need to incorporate data about their asymptotic behavior, more specifically its dependence on angles around the singularity. This data is known as \textbf{Stokes data}, and is well understood in dimension $1$, having several equivalent descriptions (see \autocite{Boalch}). The description we choose was first laid out in \autocite{DeligneMalgrangeConnToSFLS}, providing a description of the Stokes data as a stalk-by-stalk filtration on the local system of solutions.

If $D$ is defined by the vanishing of a local coordinate $z$, the set of germs of functions $\{e^q | q \in \C[z^{-1/\infty}]\}$ is used to represent the possible growth rates. Due to the fact that these functions may be multi-valued, this set is more appropriately a covering space $\mathcal{I}$ over $\partial \widetilde{X}(D) \cong S^1$; the fiber above $\theta$ is naturally ordered by the growth rate of the functions as $z \to 0$ along the ray of angle $\theta$. A \textbf{Stokes filtration} on a local system $V$ on~$\widetilde{X}(D)$ then consists of a choice of a finite subcover $I$ of $\mathscr{I}$, called the filtration's \textbf{irregular class}, combined with a stalk-by-stalk filtration of $V|_{\partial \widetilde{X}(D)}$ by $I$.  In \cite{DeligneMalgrangeConnToSFLS}, it is shown that this produces an equivalence of categories
\begin{equation}\label{eq:MalgrangeIrrRH}
\left\{
  \begin{tabular}{@{} c @{}}
    Locally free $\scrO_X(\ast D)$-modules \\ 
    equipped with a flat connection
  \end{tabular}
\right\}
\longleftrightarrow
\left\{
  \begin{tabular}{@{} c @{}}
    Stokes filtered local\\
    systems on $\widetilde{X}(D)$
  \end{tabular}
\right\}.
\end{equation}
We review this correspondence in \cref{sec:QFilsAndRH}.

A useful visualization of the irregular class, and its determination of the Stokes filtration, can be obtained by graphing the partial orders of the irregular class's fibers on angles around the singularity. This produces an immersed curve in $S^1 \times \R$ known as a \textbf{Stokes diagram}. Its use dates back even before Hilbert's problem, to Stokes' treatment of the Airy equation in \autocite{Airyeqn}. A further link to contact topology can then be obtained by viewing the Stokes diagram as a front diagram for a Legendrian link $\Lambda$ in $T^\infty (S^1 \times \R)$. In this case, the data of a Stokes filtered local system then produces a sheaf on $S^1 \times \R$ with singular support in $\Lambda$. This relationship can be upgraded to a functorial inclusion of the category of Stokes filtered local systems of a fixed irregular class into the category $\mathbf{Sh}_\Lambda(S^1 \times \R)$ of sheaves with singular support on $\Lambda$.

The category $\mathbf{Sh}_\Lambda(S^1 \times \R)$ is central in contact topology, as it is a Legendrian isotopy invariant of $\Lambda$ \autocite{GKSquantizedisotopies, STZ}, and is equivalent to the category of augmentations of its Legendrian contact dg algebra; see e.g.~ \autocite{AugAreSheaves}. It has proved useful in proving non-displaceability theorems \autocite{ tamarkin2008microlocalconditionnondisplaceablility,GKSquantizedisotopies} and distinguishing Lagrangian fillings \autocite{casals2022infinitelylagrangianfillings}, among other applications; see also \autocite{guillermoubig}. It also has an explicit algebraic description \autocite{STWZ, angelthesis}. The relation between these two categories has been considered in the literature (see e.g.~ \autocites[\S~3.3]{STWZ}{Su_2025}{casals2025spectralnetworksbettilagrangians}), but a detailed verification of its properties has so far not appeared. It also remains to be understood whether there is a choice-free intrinsic equivalence to $\mathbf{Sh}_\Lambda(S^1 \times \R)$. For instance, the above description of the Stokes diagram only defines it up to isotopy. It would be desirable to have the following, more intrinsic, construction:

\begin{hopetheorem*}
Let $X$ be a Riemann surface with a set of marked points $D$. Forgetting the holomorphic structure on $X$, we can then define the real $4$-manifold $T^\ast (N_DX)$, the cotangent bundle of the normal bundle of $D$ in $X$. Deleting the zero section of the cotangent bundle and taking the quotient by the $\R_{>0}$-action on cotangent fibers yields the $3$-manifold $T^\infty(N_DX)$, which carries a canonical contact structure. From an $\scrO_X(\ast D)$-connection $(\mathscr{M}, \nabla)$, the goal is then to construct a Legendrian link $\Lambda\subseteq T^\infty (N_DX)$ such that its Legendrian isotopy type depends only on the irregular class of $(\mathscr{M}, \nabla)$'s singularities. This link should also yield a Stokes diagram for $\mathscr{M}$ as a front diagram in $N_DX$ as its image under a fibration with Legendrian fibers.
\end{hopetheorem*}

\noindent This problem motivated the development of this work, and a partial resolution is given by \Cref{thm:MainTheorem} below.

\subsection{Main results}\label{sec:MainResults}
The first result of this article addresses the equivalence of categories appearing in the Betti and microlocal contexts. To be precise about our terminology, a \textbf{Stokes diagram} for an irregular class $\mathscr{T}$ is an immersed curve which determines the ordering on $\mathscr{T}$ exactly at all points. A \textbf{weak Stokes diagram}, in contrast, need not reflect the instantaneous changes in the order. We only require that, near each point where the ordering changes, it is a braid diagram capturing the induced permutation on the fibers of $\mathscr{T}$. We then have the following two results:
\begin{restatable}[Inclusion of the Betti category into a microlocal sheaf category]{theorem}{SFIntoSh}\label{thm:SF->ShFunctor}
    Let $X$ be an open disc in~$\C$ containing $0$, and let $\mathscr{T}$ be an irregular class on $\widetilde{X}(0)$.
    \begin{enumerate}
        \item \label{thm:pt:SDDeterminesInc} Given a Stokes diagram $\gamma$ for $\mathscr{T}$, there exists a full and faithful inclusion of categories
        \[ \mathscr{S}_\gamma : \mathcal{C}_B(\mathscr{T}) \to \mathbf{Sh}_{\Lambda_{\gamma}}(\partial\widetilde{X}(0) \times \R_z)_0, \]
        where $\Lambda_{\gamma}$ is the Legendrian in the real unit cotangent bundle $T^\infty( \partial\widetilde{X}(0) \times \R_z)$ obtained by coorienting~$\gamma$ in the negative $z$ direction.
        \item \label{thm:pt:WeakSDExist} Given a weak Stokes diagram $\gamma$ for $\mathscr{T}$, there exists a full and faithful inclusion 
        \[ \mathscr{S}_\gamma^w : \mathcal{C}_B(\mathscr{T}) \to \mathbf{Sh}_{\Lambda_\gamma}(\partial\widetilde{X}(0) \times \R_z)_0. \]
    \end{enumerate}
\end{restatable}

\noindent
\Cref{thm:SF->ShFunctor} is proved in \cref{sec:SF->ShFunctor}; we show all results by passing to the more general setting of a local system filtered by a sheaf of partially ordered sets. As suggested by our terminology, a Stokes diagram is a weak Stokes diagram, and thus \Crefpart{thm:SF->ShFunctor}{thm:pt:SDDeterminesInc} is an immediate corollary of \Crefpart{thm:SF->ShFunctor}{thm:pt:WeakSDExist}. However, the methods of proof for each part differ significantly, so we report them as two distinct theorems.

As discussed above, the existence and general form of the inclusion in \Crefpart{thm:SF->ShFunctor}{thm:pt:SDDeterminesInc} has been referenced in the literature; see e.g. ~\autocites{STWZ}{Su_2025}{casals2025spectralnetworksbettilagrangians}. Here, we make the construction of this functor explicit and verify its properties.

We also highlight that no Stokes diagram can be drawn for some irregular classes (see \Cref{ex:ImpossibleStokesDiagram}), thus motivating the introduction of a weak Stokes diagram. \Crefpart{thm:SF->ShFunctor}{thm:pt:WeakSDExist} then states that this weaker notion is sufficient to provide a link between the Betti and microlocal sheaf categories.

The second result of this article explains how to construct a Legendrian link intrinsically from a meromorphic connection by using the $r$-characteristic variety introduced in \autocite{Laurent}, partially achieving the guiding principle above.

\begin{restatable}[Intrinsic definition of a Legendrian associated to a connection]{theorem}{StokesLegendrian}\label{thm:MainTheorem}
    Let $X$ be a Riemann surface, $D \subset X$ a discrete set of points, and $r \in \Q_{>0}$. We obtain a contact manifold $C_r$ as an $\R_{>0}$-quotient of an open subset of $T^\ast(N_DX)$. Given an $\scrO_X(\ast D)$-connection $(\mathscr{M}, \nabla)$, we also obtain a Legendrian $\Lambda_{D, r}(\mathscr{M}, \nabla) \subset C_r$ as an $\R_{>0}$-quotient of an open subset of the $r$-characteristic variety $Ch_{D, r}(\mathscr{M}, \nabla)$. These objects satisfy the following:
    \begin{enumerate}
        \item \label{thm:pt:Contactomorphic} $C_r$ is contactomorphic to $T^\infty (\partial\widetilde{X}(D) \times \R)$;
        \item \label{thm:pt:DependsOnIrregType} $\Lambda_{D, r}(\mathscr{M}, \nabla)$ is determined by the irregular class of $(\mathscr{M}, \nabla)$'s singularity at $0$, and is nonempty precisely when $r$ is a slope of the irregular class associated to $(\mathscr{M}, \nabla)$;
        \item \label{thm:pt:Submersion} For each $r$, there exists a submersion $\pi_r : C_r \to \partial\widetilde{X}(D)  \times \R$ with noncompact Legendrian fibers so that, if the exponential factors of $(\mathscr{M}, \nabla)$ are all monomials of degree $s$, then $\pi_s(\Lambda_{D, s}(\mathscr{M}, \nabla))$ is a Stokes diagram for $\mathscr{M}$.
    \end{enumerate}
\end{restatable}

\noindent
\Cref{thm:MainTheorem} is established in \cref{sec:StokesLegendrian}. This result is motivated by an attempt to achieve an intrinsically geometric construction of the Stokes diagram as a front, as outlined in \cref{sec:Context}. \Cref{thm:MainTheorem} does not quite establish that the map recovering the Stokes diagram is the canonical projection. 

The $r$-characteristic variety associated to an $\scrO_X(\ast D)$-connection is introduced in \autocite{Laurent}, and further properties are presented in \autocite{Sabbahshort, Sabbahlong}; it provides our initial bridge between the category of connections and the symplectic world. We note that \Crefpart{thm:MainTheorem}{thm:pt:DependsOnIrregType} follows from properties of $Ch_{D, r}$ described in \autocite{Sabbahlong}.

The $\R_{>0}$-quotient of $Ch_{D, r}(\mathscr{M}, \nabla)$ was also considered in \autocite{Sabbahlong} for more general $X$ and $D$. There, it is observed that the Stokes space embeds into $\partial\widetilde{X}(D) \times S^1$, and that this embedding encodes the growth rates of $(\mathscr{M}, \nabla)$'s solutions. We review this work in \cref{sec:ChIntro}.
Our contribution is to extend this quotient to the ambient space $T^\ast N_D X$, and to endow this quotient with a contact structure for which the Stokes space is a Legendrian. We also make minor modifications to the embedding into $\partial\widetilde{X}(D) \times S^1$, obtaining the map of \Crefpart{thm:MainTheorem}{thm:pt:Submersion} and recovering the Stokes diagram.

The construction of $C_r$ and $\Lambda_{Y, r}(\mathscr{M}, \nabla)$ is laid out in \cref{sec:MainConstruction}; the properties of these objects are shown in \cref{sec:StokesLegProperties}. We emphasize that the map in \Crefpart{thm:MainTheorem}{thm:pt:Submersion} is not a fibration (though it does satisfy a weaker form of unique lifting of immersed curves, cf. \Cref{prop:QuasiFrontProj}).\\

\noindent {\bf Acknowledgements}. This work would not have been possible without the guidance of my Ph.D. advisor, Roger Casals; his direction was invaluable. I would also like to thank Eric Babson and Andrew Waldron for their input and comments on early drafts of this article, Orsola Capovilla-Searle for her support and advice during my transition to research, and my fellow students \'Angel Rodr\'iguez-L\'opez, Alex Simons, Allison Wong, and Bryce Thompson for their interest and enlightening discussions on contact topology and microlocal sheaf theory.\\

\noindent {\bf Artificial intelligence disclosure.} Claude Sonnet 5.5 played a role in the proof of \Cref{lem:FactorRelPos}; in particular, Claude was prompted to produce an elementary proof of an analogous classical result for complete flags. The strategy of this proof was then applied with few changes to \Cref{lem:FactorRelPos} by the author. Claude Sonnet 4.6 also produced \Cref{fig:ImpossibleSD} from a provided text description. Apart from this, all other results and figures in this article were obtained without the assistance of artificial intelligence software.

\subsection{Notation and conventions}

A \textbf{marked Riemann surface} will refer to a tuple $(X, D)$, with $X$ a Riemann surface and $D \subset X$ a discrete set of points. $\scrO_X$ will denote the sheaf of holomorphic functions on $X$, $\scrO_X(\ast D)$ the $\scrO_X$-algebra of meromorphic functions on $X$ with locus of poles contained in $D$, and $\Omega_X^1$ the $\scrO_X$-module of holomorphic $1$-forms.

All real manifolds will be analytic. If $X$ is such a manifold, and $Y$ is a closed submanifold, $N_YX$ will denote its normal bundle. Given local coordinates $(\mathbf{x}, \mathbf{y})$ so that $Y = \{\mathbf{x} = 0\}$, we will reuse $\mathbf{x}$ to denote the corresponding bundle coordinates on $N_YX$. We use $T^\infty X$ to denote the unit cotangent bundle $(T^* X \setminus X) / \R_{>0}$, which we give its natural contact structure.

$\mathfrak{S}_n$ will denote the symmetric group on $n$ letters. For each $i \in \{1, \dots, n-1\}$, $s_i$ will denote the transposition of adjacent elements $(i\; i+1)$.
Any free (or locally free) algebraic objects will be of finite rank. 
We will denote the category of sheaves of $\C$-vector spaces on a topological space $X$ by $\mathrm{Sh}(X)$, and its bounded derived category by $\mathbf{Sh}(X)$. $\mathrm{LocSys}(X)$ will denote the full subcategory of $\mathrm{Sh}(X)$ consisting of \textbf{local systems}, that is, sheaves locally isomorphic to a constant sheaf with values in a finite-dimensional $\C$-vector space. When $I$ is a covering space over $X$, we frequently also use $I$ for its sheaf of sections.

\section{Contact topology and sheaf theory}\label{sec:SS}
We now give a quick overview of constructible sheaves, singular support, and the microlocal sheaf category $\mathbf{Sh}_{\Lambda}$ associated to a Legendrian $\Lambda$. A detailed treatment of singular support in full generality is provided in \autocite{kssheaves}. A more focused account of singular support's specific relevance to contact topology is given in \autocite{STZ}.
Throughout this section, $X$ will be a real analytic manifold.

\subsection{Singular support}

\begin{definition}\label{def:SingularSupport}\autocite[Def. 5.1.2]{kssheaves}
    Let $\mathscr{F}$ be an object of $\mathbf{Sh}(X)$, $(x, \xi) \in T^\ast X$, and $f$ a smooth function defined in a neighborhood $U$ of $x$ with $f(x) = 0$ and $df_x = \xi$.
    Define
    \[ \mathscr{F}^f_{(x, \xi)} = \left(R\Gamma_{\{x \in U : f(x) \leq 0\}}\mathscr{F}\right)_x \]

    $\mathscr{F}$'s \textbf{singular support} $SS(\mathscr{F})$ is then defined to be the set of $(x, \xi) \in T^\ast X$ so that, for some $f$ as above, 
    \[ \mathscr{F}^f_{(x, \xi)} \neq 0. \qedhere\]
\end{definition}
Here, for a locally closed subset $Z \subset X$, $\Gamma_Z : \mathrm{Sh}(X) \to \mathrm{Sh}(X)$ returns the subsheaf consisting of sections supported on $Z$. $R\Gamma_Z$ is its right derived functor.

Intuitively, $SS(\mathscr{F})$ captures the points and codirections along which sections of $\mathscr{F}$ fail to propagate. It is a closed, coisotropic, $\R_{>0}$-conic subset of $T^\ast X$, whose intersection with the $0$-section is precisely the support of $\mathscr{F}$.
It is also additive, in the sense that given a distinguished triangle 
\[ \mathscr{F} \to \mathscr{G} \to \mathscr{H} \xrightarrow[+1]{} \]
in $\mathbf{Sh}(X)$, $SS(\mathscr{G}) \subseteq SS(\mathscr{F}) \cup SS(\mathscr{H})$.
We will use $SS_\infty(\mathscr{F})$ to denote the image of $SS(\mathscr{F}) \cap T^\ast X \setminus X$ under the quotient map $T^\ast X \setminus X \to T^\infty X$.

The following example is both instructive and useful to us in the next section:
\begin{example}\label{ex:SingSuppExamples}
    Let $Z \subset X$ be a closed subset with smooth boundary, and $V$ a (nonzero) local system on $Z$. Let $\Lambda_i \subset T^\infty X$ denote the Legendrian lift of $\partial Z$ given by the coorientation pointing into $Z$.  Then $V_Z$, the extension by $0$ of $V$ to $X$, has singular support $\Lambda_i$.

    Similarly, let $U \subset X$ be an open subset with $\partial\overline{U}$ smooth, and let $V$ be a nonzero local system on $U$. Let $\Lambda_o \subset T^\infty X$ be the Legendrian lift of $\partial \overline{U}$ given by the coorientation pointing out of $U$. Then $SS_\infty(V_U) = \Lambda_o$. 
\end{example}

\noindent
Now fix a Legendrian $\Lambda \subset T^\infty X$. 
\begin{definition}
    Let $X$ be a real manifold, and $\Lambda \subset T^\infty X$ a Legendrian. Denote by $\mathbf{Sh}_\Lambda(X)$ the full subcategory of $\mathbf{Sh}(X)$ whose objects are the complexes $\mathscr{F}$ with $SS_\infty (\mathscr{F}) \subset \Lambda$.
\end{definition}
\begin{theorem}\autocite{GKSquantizedisotopies, STZ}
    $\mathbf{Sh}_\Lambda(X)$ is a Legendrian isotopy invariant, in the sense that a compactly supported Hamiltonian isotopy from $\Lambda$ to $\Lambda'$ induces an equivalence of categories $\mathbf{Sh}_\Lambda(X) \cong \mathbf{Sh}_{\Lambda'}(X)$.
\end{theorem}

\noindent
For this reason, among others, this category is of great interest in contact topology.

We borrow the following notation from \autocite{STZ}:
\begin{definition}
    Let $X$ be the interior of a manifold with boundary $X'$ with a distinguished boundary component. The category $\mathbf{Sh}_{\Lambda}(X)_0$ denotes the full subcategory of $\mathbf{Sh}_{\Lambda}(X)$ consisting of sheaves vanishing near the distinguished boundary component.
    For $X = S^1 \times \R_z$, we will use $\mathbf{Sh}_{\Lambda}(X)_0$ to denote sheaves vanishing for $z$ near $-\infty$.
\end{definition}

\subsection{Constructible sheaves} \label{sec:Constructibility}
Sheaves are extremely general objects, and accordingly can be difficult to describe or manipulate without additional tools. In our setting, however, we may take advantage of the fact that many of our sheaves will be \textbf{constructible}, enabling a combinatorial description. We review this description below. Throughout this section, $\mathcal{S}$ will denote a Whitney stratification of $X$ by subanalytic subsets.

\begin{definition}\label{def:Constructibility}
We say a sheaf $\mathscr{F}$ of $\C$-vector spaces on $X$ is \textbf{constructible with respect to $\mathcal{S}$} if its restriction to each stratum is locally constant.
We denote by $\mathbf{Sh}_{\mathcal{S}}(X)$ the full subcategory of $\mathbf{Sh}(X)$ consisting of complexes whose cohomology sheaves are constructible with respect to $\mathcal{S}$.
\end{definition}

Constructibility can be detected by a singular support condition:
\begin{theorem} \autocite[Prop.~8.4.1]{kssheaves}\label{thm:ConstructibilityAndSS}
$\mathscr{F}$ is constructible with respect to $\mathcal{S}$ if and only if $SS(\mathscr{F})$ is contained in the conormal bundle
    \[ T^\ast_{\mathcal{S}} X := \bigsqcup_{\mathcal{S}_i \in \mathcal{S}} T_{\mathcal{S}_i}^\ast X. \] 
\end{theorem}
Given a Legendrian $\Lambda \subseteq T^\infty X$, its image under the front projection $\pi : T^\infty X \to X$ induces a stratification $\mathcal{S}_\Lambda$ of $X$, taking as $0$-strata the singular points of $\pi(\Lambda)$, as $1$-strata the arcs making up the remainder of $\pi(\Lambda)$, and as $2$-strata the connected components of $X \setminus \pi(\Lambda)$. $\Lambda$ is then contained in the image of $T^\ast_{\mathcal{S}_\Lambda} X$ in $T^\infty X$. Thus, the category $\mathbf{Sh}_\Lambda(X)$ is a full subcategory of $\mathbf{Sh}_{\mathcal{S}_\Lambda}(X)$.

Under a regularity condition on $\mathcal{S}$, objects of the category $\mathbf{Sh}_\mathcal{S}(X)$ admit a combinatorial description.

\begin{definition}\label{def:RegularStratifications}
    Let $\mathcal{S}_i$ be a stratum of $\mathcal{S}$.
    Define the \textbf{star} of a stratum $\mathcal{S}_i$ to be the union of all strata which contain $\mathcal{S}_i$ in their closure.
    We say that a Whitney stratification is \textbf{regular} if every stratum, and every star of every stratum, is contractible.
\end{definition}

\begin{definition}\label{def:PosetCategory}
    We identify $\mathcal{S}$ with a poset category whose objects are strata $\mathcal{S}_i$ of $\mathcal{S}$, and whose sets of morphisms are
    \[ \Hom(\mathcal{S}_i, \mathcal{S}_j) := \begin{cases} \{\ast\} & \text{ if $\mathcal{S}_j \subseteq \sstar(\mathcal{S}_i)$} \\ \emptyset & \text{ otherwise.} \end{cases} \]
    If it exists, the unique morphism $\mathcal{S}_i \to \mathcal{S}_j$ is referred to as the \textbf{generization} morphism.\\
    Denote by $\mathbf{Fun}(\mathcal{S}, \C)$ the category of functors from $\mathcal{S}$ to the derived category of $\C$-vector spaces.
\end{definition}

\begin{proposition}\label{prop:ConstSheavesAsFunctors}\autocite{shepard1985cellular}
    If $\mathcal{S}$ is regular, then the functor $\Gamma_\mathcal{S} : \mathbf{Sh}_{\mathcal{S}} \to \mathbf{Fun}(\mathcal{S}, \C)$ defined by
    \[ \Gamma_\mathcal{S}(\mathscr{F}) = [s \mapsto \Gamma(\sstar(s); \mathscr{F})] \]
    is an equivalence.
\end{proposition}
It should be noted that, when $\mathcal{S}$ is regular, for every stratum $s \in \mathcal{S}$ and every point $x \in s$, there is a canonical isomorphism $\Gamma(\sstar(s); \mathscr{F}) \cong \mathscr{F}_x$.
In \autocite{STZ}, the above results are used to describe $\mathbf{Sh}_\Lambda(X)$ combinatorially for $X = \R^2$ or $S^1 \times \R$, and for suitably generic $\Lambda$:
First, the stratification $\mathcal{S}_\Lambda$ is refined to a regular stratification $\mathcal{S}$; second, additional conditions are placed on objects of $\mathbf{Fun}(\mathcal{S}, \C)$ to obtain a subcategory $\mathbf{Fun}_{\Lambda}(\mathcal{S}, \C)$ which is the image of $\mathbf{Sh}_{\Lambda}(X)$ under the above equivalence.



\section{Filtered local systems and Riemann--Hilbert}\label{sec:QFilsAndRH}

In this section, we introduce the notion of a filtration of a local system by an index sheaf of partially ordered sets, and illustrate how objects of this type arise as the classifying object in the irregular version of the Riemann--Hilbert correspondence. The general approach borrows heavily from \autocite{IDFM} and \autocite{Boalch}.

\subsection{$\mathscr{Q}$-filtrations}
In this section, we establish some linear algebraic lemmas that will feature in the proof of \Cref{thm:SF->ShFunctor}, and introduce the notion of a filtration of a local system by an index sheaf of partially ordered sets. The basic definitions are borrowed from \autocite{IDFM}, where they are stated in more generality.

\subsubsection{Linear algebraic preliminaries}\label{sec:LinearAlgebra}
Here we make clear the definitions of ``filtration'' and ``grading'' in this text, and record some lemmas on partial flags.

\begin{definition}
    Let $I$ be a set, and $V$ a vector space over $\C$.
    
    An \textbf{$I$-grading} of $V$ is a direct sum decomposition $V = \bigoplus_{q \in I} W_q$. The \textbf{dimension vector} of an $I$-grading is the map $I \to \N$ defined by $q \mapsto \dim W_q$.
    
    Now suppose $I$ is totally ordered by $\leq$. An \textbf{$(I, \leq)$-filtration} on $V$ is a collection of subspaces $\{F^q\}_{q \in I}$ of $V$ so that $p \leq q \implies F^p \subseteq F^q$, and so that there exists some $q \in I$ so that $F^q = V$. The \textbf{dimension vector} of an $(I, \leq)$-filtration is the map $I \to \N$ defined by
    \[ q \mapsto \dim \left( F^q / \sum_{p < q} F^p \right). \]
    A filtration is \textbf{proper} if its dimension vector is positive, or equivalently if $p \neq q \implies F^p \neq F^q$.

    We say an $I$-grading $\{W_q\}_{q \in I}$ \textbf{splits} an $(I, \leq)$-filtration $\{F^q\}_{q \in I}$ if, for every $q \in I$,
    \[ F^q = \sum_{p \leq q} W_p. \qedhere\]
\end{definition}

\begin{definition}
    Let $\leq, \preceq$ be two total orders on $I$. Let $F$ be an $(I, \leq)$-filtration on $V$, and $G$ an $(I, \preceq)$-filtration on $V$. We say that $F$ and $G$ satisfy the \textbf{Stokes condition} if there exists an $I$-grading of $V$ splitting both $F$ and $G$.
\end{definition}

Throughout most of the paper, we adopt this general definition of a filtration as being indexed by an arbitrary poset, as this is the language that Stokes filtrations are typically expressed in. However, the following closely related notion is more typical when working with the microlocal sheaf category, and will be useful to us in the proof of \Crefpart{thm:SF->ShFunctor}{thm:pt:WeakSDExist}.

A \textbf{partial flag} $F$ on $V$ is a chain of subspaces
\[ 0 = F^0 \subsetneq F^1 \subsetneq \cdots \subsetneq F^n = V, \]
while a \textbf{complete flag} is a partial flag with $\dim F^i = i$. There is a well-developed theory of partial flags, and many of the concepts in that theory are applicable to our situation.
However, this theory applies in considerably more generality than is necessary for us. In particular, we do not need any notions besides those that arise in the case of complete flags. To keep this article self-contained, we restate and reprove several consequences of this theory in elementary terms. A quick overview of the theory of complete flags appears in \autocite[\S~3.2]{casals2024clusterstructuresbraidvarieties}.

\begin{definition}
    Let $\sigma \in \mathfrak{S}_n$, and let $F = \{F^i\}_{i=0}^n$ and $G = \{G^i\}_{i=0}^n$ be two partial flags on $V$ of length $n$. We say $F$ and $G$ are in \textbf{relative position $\sigma$} if there exists a grading 
    \begin{equation} V = \bigoplus_{i=1}^n W_i \end{equation}
    so that for all $i$, $F^i = \bigoplus_{j \leq i} W_j$ and $G^i = \bigoplus_{j \leq i} W_{\sigma(j)}$. We then write $F \xrightarrow{\sigma} G$.
\end{definition}
This is an antisymmetric relation, in that $F \xrightarrow{\sigma} G$ if and only if $G \xrightarrow{\sigma^{-1}} F$. Given partial flags $F, G$, there exists at most one permutation $\sigma$ so that $F \xrightarrow{\sigma} G$. If $F$ and $G$ are complete flags, there is exactly one such permutation.\\
This notion is closely related to the Stokes condition:

\begin{definition}
    Let $(I, \leq)$ be a finite totally ordered set, $n = |I|$, and $\sigma \in \mathfrak{S}_n$. Label the elements of $I$ by $\{q_i\}_{i=1}^n$ so that $q_1 \leq q_2 \leq \dots \leq q_n$. Let $\leq_\sigma$ denote the total order on $I$ defined by
    \[ q_{\sigma(1)} \leq_\sigma q_{\sigma(2)} \leq_\sigma \cdots \leq_\sigma q_{\sigma(n)}. \qedhere\]
\end{definition}

It is then immediate that we have the following:

\begin{proposition}\label{prop:StokesCond<-->RelPos}
    Let $(I, \leq)$ be a finite totally ordered set, and $\sigma \in \mathfrak{S}_{|I|}$. Let $F$ be a proper $(I, \leq)$-filtration and $G$ a proper $(I, \leq_\sigma)$-filtration on $V$. Then $F$ and $G$ satisfy the Stokes condition if and only if $F \xrightarrow{\sigma} G$ as partial flags.
\end{proposition}

Let $\sigma \in \mathfrak{S}_n$. A minimal length factorization $\sigma = s_{i_1}s_{i_2} \dots s_{i_k}$ is known as a \textbf{reduced word} for $\sigma$. 
The set of \textbf{inversions} of $\sigma$ is the set
\[ \mathrm{Inv}(\sigma) := \{(i, j) \in \{1, \dots, n\}^2 : i < j \text{ and } \sigma(i) > \sigma(j)\}.\]
The \textbf{Bruhat order} $\leq_B$ on $\mathfrak{S}_n$ is defined as follows:
\[ u \leq_B v \iff \text{ a subword of a reduced word for $v$ is a reduced word for $u$.} \] 
If $u <_B v$, then $\mathrm{Inv}(u) \subsetneq \mathrm{Inv}(v)$.

We then have the following result, which is a direct analogue of \autocite[Lem.~3.2]{casals2024clusterstructuresbraidvarieties}.

\begin{lemma}\label{lem:FactorRelPos}
    Let $\sigma \in \mathfrak{S}_n$ and choose a transposition $s_k$ so that $\sigma <_B \sigma s_k$. Let $F$ and $G$ be partial flags of length $n$, with $F \xrightarrow{\sigma s_k} G$. There exists a unique partial flag $H$ so that $F \xrightarrow{\sigma} H \xrightarrow{s_k} G$.
\end{lemma}
\begin{proof}
    Choose a decomposition $V = \bigoplus_{i=1}^n W_i$ so that 
    \[ F^i = \bigoplus_{j \leq i} W_j, \quad G^i = \bigoplus_{j \leq i} W_{\sigma s_k(j)}. \]
    Existence follows immediately by setting 
    \[ H^i = \sum_{j \leq i} W_{\sigma(j)}. \]
    For uniqueness, suppose that $H_\ast$ is then a distinct partial flag satisfying the lemma's conclusion. Since $H_\ast$ and $H$ are both in relative position $s_k$ to $G$, $H^j_\ast \neq H^j$ only when $j = k$.
    We then choose $P \subset V$ so that 
    \[ H^k_\ast = H^{k-1} \oplus P. \] 
    Note that we must have $P \subset H^{k+1}_\ast = H^{k+1}$, so $P \subset W_{\sigma(k)} \oplus W_{\sigma(k+1)}$. We must also have $P \neq W_{\sigma(k)}$, since $H_\ast^k \neq H^k$. We then define, for $i\in \{1, \dots, n\}$, 
    \[ W_i' = \begin{cases} W_i & i \neq \sigma(k+1) \\ P & i = \sigma(k+1). \end{cases} \]
    We then claim that this is a grading of $V$ demonstrating that $F \xrightarrow{\sigma s_k} H_\ast$, a contradiction.  
    
    First we consider $F$. It is plain that $\bigoplus_{j\leq i} W_j' = F^i$ for $i < \sigma(k+1)$, and the same for $i > \sigma(k+1)$ will follow if we can show that $F^{\sigma(k+1)}$ is as claimed.
    For $a = \sigma(k+1)$, 
    \[ \bigoplus_{j \leq a} W_j' = F^{a-1} \oplus P. \]
    Since $\sigma <_B \sigma s_k$, $\mathrm{Inv}(\sigma) \subsetneq \mathrm{Inv}(\sigma s_k)$, which is only possible if $\sigma(k) < a$.
    Therefore, $W_{\sigma(k)}'$ is already contained in $F^{a-1}$, and 
    \[ F^{a-1} \oplus P = F^{a-1} \oplus W_a = F^a. \]

    Next, consider $H_\ast$. Again, $\bigoplus_{j \leq i} W_{\sigma s_k(j)}' = H^i_\ast$ is clear for $i < k + 1$, and will follow for $i > k+1$ if  $H_\ast^{k+1}$ is as claimed. We have
    \[ H_\ast^{k+1} = H^{k-1} \oplus W_{\sigma(k)} \oplus W_{\sigma(k+1)} = H^{k-1} \oplus P \oplus W_{\sigma(k)} = H_\ast^{k} \oplus W'_{\sigma s_k(k+1)},\]
    proving the claim.
\end{proof}

As an immediate consequence, we have the following result allowing us to factor a pair of flags in relative position into a chain of flags that differ in a single subspace:
\begin{corollary}\label{cor:FactorRelPos}
    Let $w \in \mathfrak{S}_n$, and let $F$ and $G$ be partial flags with $F \xrightarrow{w} G$. Choose a minimal length factorization of $w$ into transpositions $w = s_{i_1}s_{i_2} \cdots s_{i_k}$. There then exists a unique sequence of flags $F_0, F_1, \dots, F_k$ so that $F_0 = F$, $F_k = G$, and
    \[ F_0 \xrightarrow{s_{i_1}} F_1 \xrightarrow{s_{i_2}} \cdots \xrightarrow{s_{i_k}} F_k. \]
\end{corollary}
\begin{proof}
    Induct on $k$ and apply \Cref{lem:FactorRelPos}.
\end{proof}

The following lemma shows that the above factorization is functorial:

\begin{lemma}\label{lem:RelPosFactoringIsFunctorial}
    Suppose that $\sigma, \pi \in \mathfrak{S}_n$ with $\sigma <_B \sigma\pi$. Let $V$ and $V'$ be vector spaces, and $(F_0, F_1, F_2)$ and $(G_0, G_1, G_2)$ tuples of flags on $V$ and $V'$, respectively, satisfying
    \[ F_0 \xrightarrow{\sigma} F_1 \xrightarrow{\pi} F_2 \text{ and } G_0 \xrightarrow{\sigma} G_1 \xrightarrow{\pi} G_2.\]
    If $T : V \to V'$ is a linear transformation so that, for all $i$, $T(F_0^i) \subseteq G_0^i$ and $T(F_2^i) \subseteq G_2^i$, we also have $T(F^i_1) \subseteq G_1^i$.
\end{lemma}
\begin{proof}
    By the previous lemma, we may assume there is a decomposition $V = \bigoplus_{i=1}^n W_i$ which proves all relative position relations among $F_0, F_1, F_2$. There exists a similar decomposition $\bigoplus_{i=1}^n W_i'$ of $V'$.
    We may then decompose any linear transformation $T : V \to V'$ into blocks $T_{ij} : W_i\to W_j'$ for $1 \leq i, j \leq n$.
    The set of $T : V \to V'$ which send $F_0$ into $G_0$ and $F_2$ into $G_2$ is then
    \[ S_{02} := \{ T: V \to V' : T_{ij} = 0 \text{ if } i > j \text{ or } \sigma\pi(i) > \sigma\pi(j) \}, \]
    and the set of $T : V \to V'$ sending $F_1$ into $G_1$ is
    \[ S_1 := \{T : V \to V' : T_{ij} = 0 \text{ if } \sigma(i) > \sigma(j)\}. \]
    The lemma will then follow from showing that $S_{02} \subseteq S_1$.
    
    Suppose $T \in S_{02}$ and choose $(i, j)$ so that $\sigma(i) > \sigma(j)$. Then either $(i, j) \in \mathrm{Inv}(\sigma)$, or $i > j$.
    If $i > j$, then $T_{ij} = 0$ is immediate from the definition of $S_{02}$.
    If $(i, j) \in \mathrm{Inv}(\sigma)$, then $(i, j) \in \mathrm{Inv}(\sigma\pi)$, since $\sigma <_B \sigma\pi$. Therefore, $\sigma\pi(i) > \sigma\pi(j)$, implying $T_{ij} = 0$. 
    Therefore, $S_{02} \subseteq S_1$.
\end{proof}

\subsubsection{Index sheaves}
Here we describe a filtration of a local system by a sheaf of partially ordered sets; the Stokes filtrations described later will be special cases of these objects.

Suppose that $\mathscr{Q}$ is a locally constant sheaf of finite sets on $S^1$. (If one prefers, $\mathscr{Q}$ can be thought of as the sheaf of sections of a finite covering space $Q \to S^1$; $Q$ can be recovered as $\mathscr{Q}$'s \'etale space.) Further suppose that $(\mathscr{Q}, \leq_\bullet)$ is a sheaf of partially ordered sets. 

For each $\theta \in S^1$, the stalk $\mathscr{Q}_\theta$ has an induced partial order $\leq_\theta$, with $u \leq_\theta v$ if and only if there exists some neighborhood $U$ of $\theta$ and two sections $f, g \in \mathscr{Q}(U)$ so that $f_\theta = u$, $g_\theta = v$, and $f \leq_U g$.

\begin{definition}\label{def:StokesDirIndexSheaf}
    The set of $\theta$ for which $\mathscr{Q}_\theta$ is not totally ordered is called the set of \textbf{Stokes directions} for $(\mathscr{Q}, \leq_\bullet)$. It is denoted $\mathbb{S}(\mathscr{Q}, \leq_\bullet)$.
    
    A locally constant sheaf of partially ordered finite sets $(\mathscr{Q}, \leq_\bullet)$ on $S^1$ is an \textbf{index sheaf} if $\mathbb{S}(\mathscr{Q}, \leq_\bullet)$ is a finite subset of $S^1$.
\end{definition}
\noindent We may denote the index sheaf $(\mathscr{Q}, \leq_\bullet)$ simply by $\mathscr{Q}$ if the partial order is clear from context.

One can visualize the ordering on an index sheaf $\mathscr{Q}$ as an immersed curve in $S^1 \times \R$. Above each interval in $S^1$ not including a Stokes direction, draw one strand for each element of the stalk of $\mathscr{Q}$, placing them top to bottom according to the ordering on the stalks. At Stokes directions, the strands associated to incomparable elements cross. 

We formalize this notion as follows:

\begin{definition}\label{def:StokesDiagramDefn}
    Let $(\mathscr{Q}, \leq_\bullet)$ be an index sheaf, and let $Q$ denote $\mathscr{Q}$'s \'etale space. The fibers of $Q$ are canonically identified with the stalks of $\mathscr{Q}$. A \textbf{Stokes diagram} for $\mathscr{Q}$ is a smooth immersion $\gamma : Q \to S^1 \times \R$ satisfying the following properties:
    \begin{enumerate}
    \item $\gamma$ is a map of fiber bundles over $S^1$;
    \item For every $\theta \in S^1$ and $q_1, q_2 \in \mathscr{Q}_\theta$, $q_1 <_\theta q_2$ if and only if $\gamma (\theta, q_1) < \gamma(\theta, q_2)$ in $\{\theta\} \times \R$. \qedhere
    \end{enumerate}
\end{definition}

\noindent As we will show later, it is not guaranteed that any given index sheaf admits a Stokes diagram.

We now define a filtration of a local system by an index sheaf, as a sheaf-theoretic generalization of the notion of a filtration of a vector space by a totally ordered set.

\begin{definition}\label{def:QFiltrations}
    Let $(\mathscr{Q}, \leq_\bullet)$ be an index sheaf. A \textbf{$(\mathscr{Q}, \leq_\bullet)$-filtration} on a local system $V$ on $S^1$ is, for each $\theta \in S^1 \setminus \mathbb{S}(\mathscr{Q}, \leq_\bullet)$, a filtration $F_\theta$ of $V_\theta$ by $(\mathscr{Q}_\theta, \leq_\theta)$. These filtrations are required to satisfy the following conditions:
    \begin{enumerate}
    \item If $U \subseteq S^1$ does not contain a Stokes direction, and $q \in \mathscr{Q}(U)$, the subsheaf of $V|_U$ defined by the family of stalks $F^q_\theta$ is locally constant;
    \item \label{def:pt:StokesCondition} For each $\theta \in \mathbb{S}(\mathscr{Q}, \leq_\bullet)$, there is a neighborhood $U$ of $\theta$ so that for any $\alpha, \beta \in U$, $F_{\alpha}$ and $F_{\beta}$ satisfy the Stokes condition.
    (We identify $V_\alpha$ and $V_\beta$ with $V_\theta$ by parallel transport.)
\end{enumerate}
A \textbf{$(\mathscr{Q}, \leq_\bullet)$-filtered local system} is a tuple $(V, F)$, with $V$ a local system on $S^1$ and $F$ a $(\mathscr{Q}, \leq_\bullet)$-filtration on $V$.
\end{definition}

\begin{remark}
A $\mathscr{Q}$-grading splitting the $(\mathscr{Q}, \leq_\bullet)$-filtration is already guaranteed to exist near non-Stokes directions, so the final condition should be interpreted as requiring that such a splitting exists in a neighborhood of every point.
\end{remark}

\begin{definition}
    Let $(\mathscr{Q}, \leq_\bullet)$ be an index sheaf and $Q$ its \'etale space. The \textbf{dimension map} of a $(\mathscr{Q}, \leq_\bullet)$-filtered local system $(V, F)$ is the unique continuous map $\mathscr{T} : Q \to \N$ so that, for every $\theta \in S^1 \setminus \mathbb{S}(\mathscr{Q}, \leq_\bullet)$, $\mathscr{T}$'s restriction to the fiber of $Q$ above $\theta$ agrees with the dimension vector of the $(\mathscr{Q}_\theta, \leq_\theta)$-filtration on $V_\theta$.
\end{definition}

We now define morphisms of $(\mathscr{Q}, \leq_\bullet)$-filtered local systems, allowing us to work categorically. We define a sheaf Hom to allow us to work locally with such objects, and omit the partial order on $\mathscr{Q}$ for clarity.
\begin{definition}
    Let $\mathscr{Q}$ be an index sheaf, and $\mathbf{V} = (V, F)$ and $\mathbf{V}' = (V', F')$ be two $\mathscr{Q}$-filtered local systems. Define the \textbf{sheaf of local morphisms $\mathbf{V} \to \mathbf{V}'$}, denoted $\shfHom_{\mathscr{Q}}(\mathbf{V}, \mathbf{V}')$, to be the subsheaf of $\shfHom_{\mathrm{Sh}(S^1)}(V, V')$ consisting of those morphisms respecting the $\mathscr{Q}$-filtration at all points where it is defined. Explicitly, $\shfHom_{\mathscr{Q}}(\mathbf{V}, \mathbf{V}')$ is the sheaf
    \[ U \mapsto \{ \phi \in \Gamma(U; \shfHom_{\mathrm{Sh}(S^1)}(V, V')) : \text{for all $\theta \in S^1 \setminus \mathbb{S}(\mathscr{Q})$, $q \in \mathscr{Q}_\theta$, $\phi(F_{\theta}^q) \subseteq F_{\theta}'^{q}$}\}. \qedhere \] 
\end{definition}

\begin{definition}
    Let $(\mathscr{Q}, \leq_\bullet)$ be an index sheaf. Define the category of $(\mathscr{Q}, \leq_\bullet)$-filtered local systems $\mathrm{LocSys}(S^1; \mathscr{Q}, \leq_\bullet)$ to have as objects the $(\mathscr{Q}, \leq_\bullet)$-filtered local systems, and as morphisms $\mathbf{V} \to \mathbf{V}'$ the global sections of $\shfHom_{\mathscr{Q}}(\mathbf{V}, \mathbf{V}')$.
    
    If $Q$ denotes $\mathscr{Q}$'s \'etale space, and $\mathscr{T} : Q \to \N$ is a continuous map, we denote the full subcategory of $\mathrm{LocSys}(S^1; \mathscr{Q}, \leq_\bullet)$ consisting of objects with dimension map $\mathscr{T}$ by $\mathrm{LocSys}_\mathscr{T}(S^1; \mathscr{Q}, \leq_\bullet)$.\\
    For $r \in \N$, $\mathrm{LocSys}_r(S^1; \mathscr{Q}, \leq_\bullet)$ will denote the objects with a constant dimension map with value $r$.
\end{definition}

At this stage, we are already able to prove the bulk of \Cref{thm:SF->ShFunctor}. However, we postpone this until \cref{sec:SF->ShFunctor}, after we have completed the introduction of the Riemann--Hilbert correspondence. 

\subsection{Irregular classes}\label{sec:IrrClasses}
We now introduce irregular classes, which are the index sheaves corresponding to Stokes filtrations together with a fixed dimension map. For this section, $(X, D)$ will denote a Riemann surface with marked points.

Let $\varpi : \widetilde{X}(D) \to X$ denote the \textbf{real oriented blowup} of $X$ around $D$. $\widetilde{X}(D)$ is a real manifold with boundary. $\varpi$ is a diffeomorphism when restricted to the preimage of $X \setminus D$, and $\partial\widetilde{X}(D) = \varpi^{-1}(D)$. Each boundary component is the preimage of a single point $d \in D$, which we denote by $\partial_d$. It is a copy of $S^1$, representing angles around each singularity $d$. We defer to \autocite[\S 8.2]{IDFM} for the details of the construction of $\varpi$ and $\widetilde{X}(D)$. Throughout the rest of this section, we work locally around a single point of $D$; thus, we may assume $X$ is the open unit disc in $\C$ with coordinate $z$, $D = \{z = 0\}$, and $\partial\widetilde{X}(D) = \partial_0 \cong S^1$; we denote the boundary simply by $\partial$. The global notions may be recovered by repeating the following constructions at every point of $D$.

There exists a covering space $\mathcal{I} \to \partial$, known as the \textbf{exponential covering space}, whose sections are equivalence classes of holomorphic functions defined on sectors around $0$. We use $\mathcal{I}$ to classify the asymptotic behavior of functions with essential singularities at $d$. A coordinate-free definition is given in \autocite[Remark 3]{twistedwildcharactervarieties}; we give a description in terms of coordinates.

Let $\mathbb{P}_z$ be the set of Puiseux polynomials in $z$ consisting only of negative order terms; that is, finite sums of the form
\begin{equation}\label{eq:Puiseux}
    \sum_i a_iz^{-k_i},\quad a_i \in \C, k_i \in \Q_{>0}.
\end{equation} 
For each $q \in \mathbb{P}_z$, analytic continuation defines a connected subcovering $\langle q \rangle \to \partial$ of $\mathcal{I}$ whose degree is the lowest common multiple of the denominators of the $k_i$. A local section of this subcovering is a branch of the multivalued function defined by analytic continuation of $q$. All connected components of $\mathcal{I}$ are obtained in this manner.
The \textbf{slope} of $q$, or its associated circle $\langle q \rangle$, is the largest $k_i$ occurring in \Cref{eq:Puiseux}.

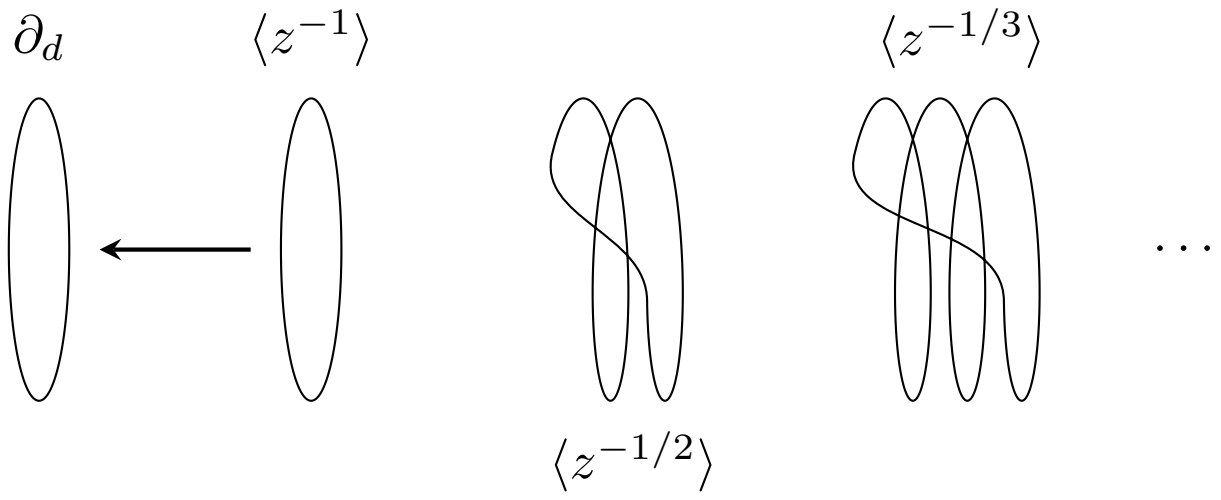
\begin{figure}[h]
\centering
\begin{tikzpicture}
    \draw[smooth, tension=0.5, color=black] plot[variable=\t, domain=0:360, samples=200]
    ({0.2*sin(\t) - 1.6}, {cos(\t)});
    \draw[thick,-stealth]  (-0.2, 0) -- (-1.2, 0);
    \draw[smooth, tension=0.5, color=black] plot[variable=\t, domain=0:360, samples=200]
    ({0.2*sin(\t) + 0.2}, {cos(\t)});
    \draw[smooth, tension=0.5, color=black] plot[variable=\t, domain=-50:610, samples=200]
    ({0.2*sin(\t) + \t / 1000 + 2}, {cos(\t)}) to[out=90,in=255] cycle;
    \draw[smooth, tension=0.5, color=black] plot[variable=\t, domain=-50:970, samples=200]
    ({0.2*sin(\t) + \t / 1000 + 4}, {cos(\t)}) to[out=90,in=255] cycle;
    \draw (-1.6,1.4) node {$\partial_d$} 
        (0.2,1.4) node {$\langle z^{-1}\rangle$}
        (2.33,-1.4) node {$\langle z^{-1/2}\rangle$}
        (4.5,1.4) node {$\langle z^{-1/3}\rangle$};

    \node[draw=none] (ellipsis1) at (6,0) {$\cdots$};
\end{tikzpicture}
\caption{A visualization of the covering space $\mathcal{I}$; note that $\langle z^{-1/2} \rangle = \langle -z^{-1/2} \rangle$, and likewise $\langle z^{-1/3} \rangle = \langle \zeta  z^{-1/3} \rangle = \langle \zeta^2 z^{-1/3} \rangle$ for $\zeta$ a third root of unity.}
\end{figure}

\noindent
We will specify finite subcovers of $\mathcal{I}$ by giving a finite subset $\Phi \subset \mathbb{P}_z$ so that $\langle q_1 \rangle \neq \langle q_2\rangle$ for all $q_1, q_2 \in \Phi$; such a set will be called a set of \textbf{exponential factors}.\\

We identify $\mathcal{I}$ with its sheaf of sections. It carries a natural partial order on its fibers.
\begin{definition}
Fix $\theta \in \partial$. The \textbf{exponential dominance ordering} $\leq_\theta$ on the fiber $\mathcal{I}_{\theta}$ is defined as follows:
$q_1 \leq_\theta q_2$ if and only if there exist $C \in \R_{>0}$, $N \in \N$ so that for every $z$ with $|z|$ sufficiently small and $\arg z$ sufficiently near $\theta$,
\[ |\exp(q_2(z) - q_1(z))| \leq C|z|^N.  \qedhere \]
\end{definition}

To obtain a more practical expression of the exponential dominance ordering on $\mathcal{I}_\theta$, first choose a branch of $\arg z$ near $\theta$, thus determining an identification of $\mathcal{I}_\theta$ with $\mathbb P_z$. Then if $q(z) = u_kz^{-k} + \text{higher degree terms}$, we have $q \leq_\theta 0$ if and only if
\begin{equation}\label{eq:CosineDominanceCondition} \cos(\arg u_k - k\theta) < 0, \end{equation}
with the choice of $k\theta\in S^1$ consistent with the choice of branch for $\arg z$.
We also have $p \leq_\theta q$ if and only if $p - q \leq_\theta 0$, so \Cref{eq:CosineDominanceCondition} determines $\leq_\theta$.

From this, one can see that if $U \subseteq \partial$ is an interval of length greater than $\pi$, any pair of sections of $\mathcal{I}$ over $U$ must be incomparable at some point. One also sees that the set of points where any two sections are incomparable is finite, yielding the following:

\begin{proposition}
    Let $I$ be a finite subcover of $\mathcal{I} \to \partial$. Then the sheaf of sections of $I \to \partial$, endowed with the exponential dominance ordering, is an index sheaf.
\end{proposition}

\begin{figure}[h]
\centering
\begin{subfigure}{0.45\textwidth}
\centering
\begin{tikzpicture}[scale=1, line width=1.5pt]
    \draw[smooth, tension=0.5, color=black] plot[variable=\t, domain=-50:970, samples=200]
    ({(2+ 0.5*cos(\t))*cos(\t)}, {(2+ 0.5*cos(\t))*sin(\t)});
    \draw[smooth, tension=0.5, color=black] plot[variable=\t, domain=0:360, samples=200]
    ({(2- 0.5*cos(\t))*cos(\t)}, {(2- 0.5*cos(\t))*sin(\t)});
    \draw[gray, thin, dashed] (0, 0) circle (2cm);
\end{tikzpicture}
\end{subfigure}
~
\begin{subfigure}{0.45\textwidth}
\centering
\begin{tikzpicture}[scale=1, line width=1.5pt]
    \draw[smooth, tension=0.5, color=black] plot[variable=\t, domain=0:360, samples=200]
    ({(2+ 0.5*cos(3*\t))*cos(2*\t)}, {(2+ 0.5*cos(3*\t))*sin(2*\t)});
    \draw[gray, thin, dashed] (0, 0) circle (2cm);
\end{tikzpicture}
\end{subfigure}
\caption{Stokes diagrams for $\{\pm z^{-1}\}$ and $\{z^{-3/2}\}$.}
\label{fig:ExStokesDiagrams}
\end{figure}
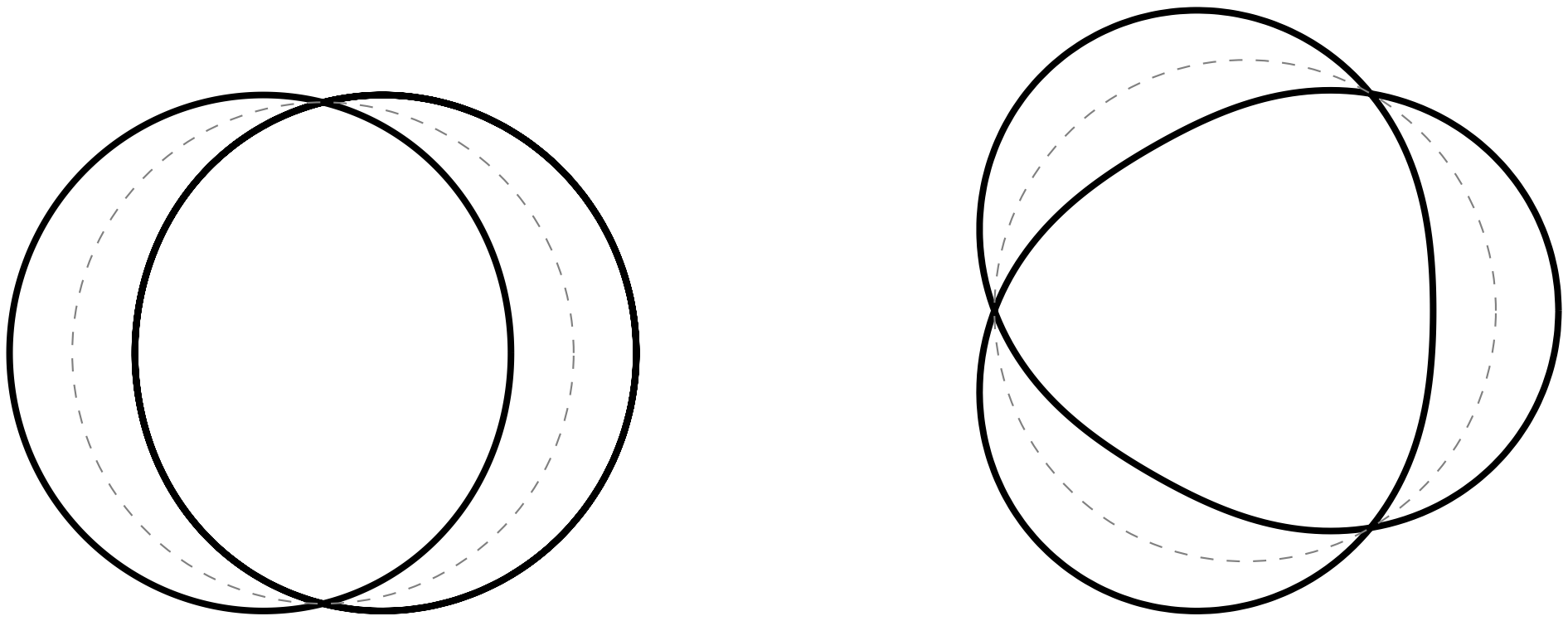

Thus, we may use the notions of the set of Stokes directions, as well as a Stokes diagram, of any finite subcover of $\mathcal{I}$. We may also refer to those notions for a set of exponential factors, or for any future object which uniquely determines a finite subcover of $\mathcal{I}$. We give some examples of Stokes diagrams for sets of exponential factors in \Cref{fig:ExStokesDiagrams}.

\noindent
The method of visualizing the dominance ordering by drawing a Stokes diagram for the covering space of active exponents was known classically; the diagram for $\Phi = \{z^{-3/2}\}$ appears in \autocite{Airyeqn}.

\begin{definition}
An \textbf{irregular class} is a continuous function $\mathscr{T} : \mathcal{I} \to \N$ which is nonzero on only finitely many connected components of $\mathcal{I}$. Equivalently, it is a finite subcover of $\mathcal{I} \to \partial$ equipped with a nonzero multiplicity on each connected component.

The finite subcover $\mathscr{T}^{-1}(\{n > 0\})$ is $\mathscr{T}$'s covering space of \textbf{active exponents}, and is denoted $I(\mathscr{T})$.
The \textbf{rank} of $\mathscr{T}$ is, for an arbitrary $\theta \in \partial$,
\[ \sum_{q \in \mathcal{I}_\theta} \mathscr{T} (q), \]
i.e. the sum of the degree of each active exponent times its multiplicity.
\end{definition}

If $\Phi$ is a set of exponential factors consisting of monomials of the same slope, drawing a Stokes diagram for $\Phi$ is a simple matter:
\begin{lemma}\label{lem:BuildStokesDiagram}
 Let $\Phi = \{\phi_i\}_{i=1}^n$ be a finite subset of $\mathbb{P}_z$ consisting of $n$ monomials of the same slope, and $I(\Phi)$ its associated finite subcover of $\mathcal{I} \to \partial$. For $r > 0$, let $\gamma_r : I(\Phi) \to \partial \times \R$ be the map
    \[ \gamma_r(\theta, q) = (\theta, \Re(q(re^{i\theta}))). \]
    For any $r$, $\gamma_r$ is a Stokes diagram for $I(\Phi)$.
\end{lemma}
\begin{proof}
    In the above case, each $\phi_i$ is of the form $u_i z^{-s}$, with $u_i \neq 0$, and each point $(q, \theta)$ of $I(\Phi)$ is a choice of branch of $\phi_i$ on a sector around $\theta$. We then have
    \begin{align*}
        \Re(q_1(z) - q_2(z)) &= \Re[(u_1 - u_2)z^{-s}]\\
        &= |z|^{-s}\Re((u_1 - u_2)e^{-si\arg z}).
    \end{align*} 
    Thus, $\gamma_\theta(q_1) < \gamma_\theta(q_2)$ if and only if $\Re((u_1 - u_2)e^{-si\theta}) < 0$, which is true if and only if $\cos(\arg(u_1 - u_2) - s\theta) < 0$.
    We then see, by \Cref{eq:CosineDominanceCondition}, that this condition is equivalent to $q_1 - q_2 <_\theta 0$.
\end{proof}
If we remove the monomiality condition, but still require all exponential factors to be of the same slope, $\gamma_r$ is a Stokes diagram for sufficiently small $r$; however, we do not need this fact, and will not prove it here.

\begin{remark}\label{rmk:SDinlit}
The typical approach used in the literature is to define the above immersed curve as \textit{the} Stokes diagram associated to a connection (see \autocites[\S~3.3]{STWZ}[Appendix B]{Su_2025}), and refer to its lift to $T^\infty(\partial \times \R)$ as the ``Stokes Legendrian'' (a name we reserve for the distinct Legendrian appearing in \Cref{thm:MainTheorem}). However, we should highlight that this construction can fail to produce a Stokes diagram for some collections of exponential factors. In fact, given the above strict definition, there exist some irregular classes that admit no Stokes diagrams, as we demonstrate in the following example.
\end{remark}

\begin{example}\label{ex:ImpossibleStokesDiagram}
    Take the set of exponential factors $\Phi = \{-t^{-3}, -t^{-1}, t^{-1}, t^{-3}\}$, and consider a neighborhood of the Stokes direction $\pi/6 \in \partial$.\\
    For $\theta$ in a sufficiently small neighborhood, $-t^{-1} <_\theta t^{-1}$; however, the pair $\pm t^{-3}$ exchange ordering at $\pi/6$.\\
    For $\theta$ before this point, we have
    \[ -t^{-3} <_{\theta} -t^{-1} <_{\theta}t^{-1} <_{\theta} t^{-3}, \]
    and for $\theta$ after, we have
    \[ t^{-3} <_{\theta} -t^{-1} <_{\theta} t^{-1} <_{\theta} -t^{-3}. \]
    No immersion $\gamma : I(\Phi) \to \partial \times \R$ can be a Stokes diagram. Any such $\gamma$ must have $\gamma(\theta, -t^{-1}) < \gamma(\theta, t^{-1})$ for $\theta$ near $\pi/6$. The requirement that $\gamma(\theta, t^{-3}) > \gamma(\theta, t^{-1})$ for $\theta < \pi/6 $ and $\gamma(\theta, t^{-3}) < \gamma(\theta, -t^{-1})$ for $\theta > \pi/6 $ then implies that $\gamma$ is not continuous.

    The problem is illustrated in \Cref{fig:ImpossibleSD}. The red strands must exchange places precisely at $\pi/6$, but the blue strands must remain separated.
\end{example}
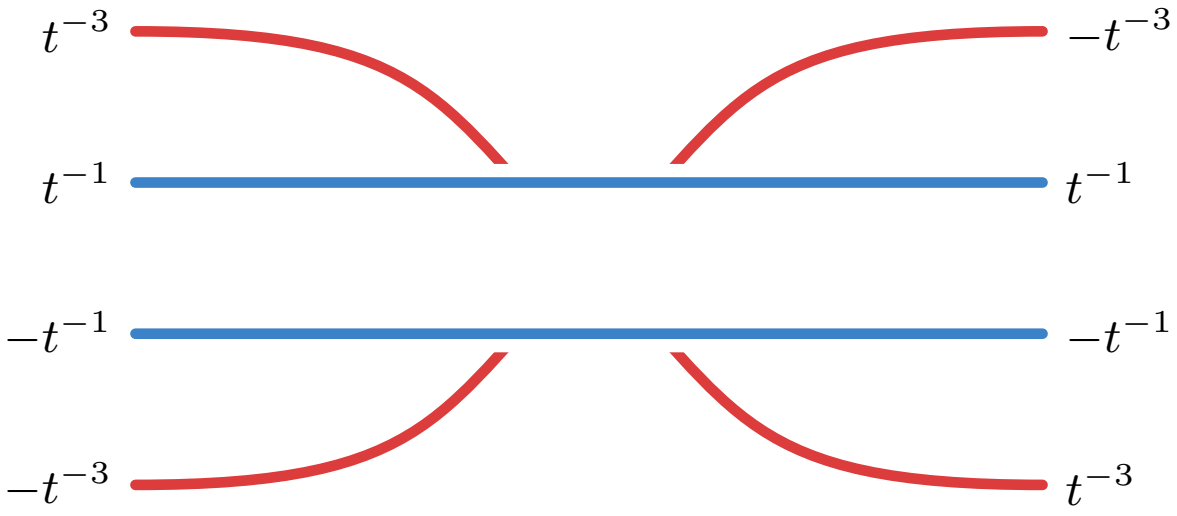
\begin{figure}[h]
\centering
\begin{tikzpicture}[line width=2pt, line cap=round, line join=round]
\definecolor{col1}{RGB}{220, 60, 60}    
\definecolor{col2}{RGB}{60, 130, 200}   
\definecolor{col3}{RGB}{60, 130, 200}   
\definecolor{col4}{RGB}{220, 60, 60}    



\draw[col1] (0,1.5) .. controls (2,1.5) and (2,1) .. (3,0)
             .. controls (4,-1) and (4,-1.5) .. (6,-1.5);

\draw[col4] (0,-1.5) .. controls (2,-1.5) and (2,-1) .. (3,0)
             .. controls (4,1) and (4,1.5) .. (6,1.5);

\fill[white] (0.5, -0.6) rectangle (5.5, 0.6);


\draw[white, line width=7pt] (0.4,0.5) -- (5.6,0.5);
\draw[white, line width=7pt] (0.4,-0.5) -- (5.6,-0.5);

\draw[col2] (0,0.5) -- (6,0.5);

\draw[col3] (0,-0.5) -- (6,-0.5);

\node[left, font=\small\sffamily] at (0, 1.5)  {$t^{-3}$};
\node[left, font=\small\sffamily] at (0, 0.5)  {$t^{-1}$};
\node[left, font=\small\sffamily] at (0,-0.5)  {$-t^{-1}$};
\node[left, font=\small\sffamily] at (0,-1.5)  {$-t^{-3}$};

\node[right, font=\small\sffamily] at (6, 1.5)  {$-t^{-3}$};
\node[right, font=\small\sffamily] at (6, 0.5)  {$t^{-1}$};
\node[right, font=\small\sffamily] at (6,-0.5)  {$-t^{-1}$};
\node[right, font=\small\sffamily] at (6,-1.5)  {$t^{-3}$};
\end{tikzpicture} 
\caption{An illustration of the impossibility of drawing a Stokes diagram for the exponential factors $\{\pm t^{-1},\pm t^{-3}\}$.}
\label{fig:ImpossibleSD}
\end{figure}

\begin{definition}
    The \textbf{Betti category of irregular class $\mathscr{T}$}, denoted $\mathcal{C}_B( \mathscr{T})$, is defined to be the category $\mathrm{LocSys}_\mathscr{T}(S^1; I(\mathscr{T}))$. An object of a Betti category is referred to as a \textbf{Stokes filtered local system}.
\end{definition}

We give a toy case demonstrating the definition below:
\begin{example}
    Identify $\partial$ with $\R / 2\pi \Z$, and consider the set of exponential factors $\Phi = \{\pm t^{-1}\}$, giving each exponent multiplicity $1$.
    We have $t^{-1} >_\theta -t^{-1}$ for $\theta \in (-\pi/2, \pi/2)$, and $t^{-1} <_\theta -t^{-1}$ for $\theta \in (\pi/2, 3\pi/2)$. $\theta = \pi/2$ and $\theta = 3\pi/2$ are Stokes directions for this pair.
    
    The only nontrivial levels of a Stokes filtration with this irregular class are $F^{-t^{-1}}_{\theta}$ for $-\pi/2 < \theta < \pi/2$ and $F^{t^{-1}}_\theta$ for $\pi/2 < \theta < 3\pi/2$. Supposing that we have a trivial rank $2$ local system $V$ on $S^1$, we can consistently identify all stalks and spaces of sections with $\C^2$; since the families $F^{-t^{-1}}_{\theta}$ and $F^{t^{-1}}_\theta$ are locally constant, they each define a line in $\C^2$. In this case, the Stokes condition is equivalent to requiring that the above subspaces are distinct lines in $\C^2$.
\end{example}
\subsection{Application to the Riemann--Hilbert correspondence}

We now give a brief overview of the irregular Riemann--Hilbert correspondence \Cref{eq:MalgrangeIrrRH}, as codified by Malgrange. The previous section defined the Betti side of the correspondence; what remains is to introduce the de Rham side and review the construction of the equivalence.

\begin{definition}
Let $X$ be a complex manifold, and $\mathscr{R}$ an $\scrO_X$-algebra. An \textbf{$\mathscr{R}$-connection} is a tuple $(\mathscr{M}, \nabla)$, with $\mathscr{M}$ a locally free $\mathscr{R}$-module and $\nabla : \mathscr{M} \to \mathscr{M} \otimes_{\scrO_X} \Omega^1_X$ a $\C$-linear map satisfying the \textbf{Leibniz rule}: for $f$ a section of $\scrO_X$ and $s$ a section of $\mathscr{M}$,
\[ \nabla(fs) = f\nabla(s) + s \otimes df. \qedhere\]
\end{definition}

\noindent We will primarily use $\scrO_X(\ast D)$-connections, which are also commonly referred to as \textbf{meromorphic connections with poles along $D$}. 

\begin{definition}
Let $\Theta_X$ denote the sheaf of vector fields on $X$. An $\mathscr{R}$-connection $(\mathscr{M}, \nabla)$ defines a $\C$-linear morphism 
\[ \nabla_\bullet : \Theta_X \to \shfHom_{\C}(\mathscr{M}, \mathscr{M}).\] 
A connection is \textbf{flat} if this morphism respects the Lie bracket (i.e. if $[\nabla_X, \nabla_Y] = \nabla_{[X, Y]}$).
\end{definition}

\noindent
We will assume from now on that all connections are flat.

\begin{definition}
    A morphism of $\mathscr{R}$-connections $\phi : (\mathscr{M}_1, \nabla_1) \to (\mathscr{M}_2, \nabla_2)$ is a morphism of the underlying $\scrO_X(\ast D)$-modules satisfying $\nabla_2 \circ \phi = (\phi \otimes id) \circ \nabla_1$.
\end{definition}

We now let $(X, D)$ denote a Riemann surface with marked points, and restrict our attention to $\scrO_X(\ast D)$-connections.

\begin{definition}
    Let $(X, D)$ denote a Riemann surface with marked points. We denote the category of flat $\scrO_X(\ast D)$-connections by $\mathcal{C}_{dR}(X, D)$, and call it the \textbf{de Rham category} of $(X, D)$.
\end{definition} 

\begin{remark}\label{rmk:DModules}
We denote by $\mathscr{D}_X$ the sheaf of differential operators on $X$; it is an $\scrO_X$-algebra, generated by $\Theta_X$. If a connection is flat, the morphism above extends to a morphism $\mathscr{D}_X \to \shfHom_{\C}(\mathscr{M}, \mathscr{M})$, thus giving a $\mathscr{D}_X$-module structure on $\mathscr{M}$. This construction gives a fully faithful functor $\mathcal{C}_{dR}(X, D) \to \mathrm{Mod}(\mathscr{D}_X)$.
\end{remark}

Let $(\mathscr{M}, \nabla)$ be an $\scrO_X(\ast D)$-connection. Given a local trivialization $\mathscr{M} \cong \scrO_X(\ast D)^k$, $\nabla$ is then of the form $d + A$, with $d$ the exterior derivative on $\scrO_X(\ast D)$ and $A$ a $k \times k$ matrix valued in $\Omega_X^1 \otimes_{\scrO_X} \scrO_X(\ast D)$.

\begin{definition}
    An $\scrO_X(\ast D)$-connection $(\mathscr{M}, \nabla)$ has a \textbf{regular singularity} at $d \in D$ if, for some local coordinate $z$ vanishing at $d$, and for some local trivialization $\mathscr{M} \cong \scrO_X(\ast D)^k$ near $d$, $\nabla$ is of the form
    \[ d + \frac{A(z)}{z} dz,\]
    with $A(z)$ a $k \times k$ matrix of holomorphic functions.
    If $(\mathscr{M}, \nabla)$ has a regular singularity at all points of $D$, we say it is \textbf{regular}.
\end{definition}

\begin{definition}\label{def:Sol}
    Define the \textbf{solution functor} $\mathrm{Sol} : \mathcal{C}_{dR}(X, D) \to \mathrm{LocSys}(X \setminus D)$ by
    \[ \mathrm{Sol}(\mathscr{M}, \nabla) = \left(\ker \nabla\right)|_{X \setminus D}. \qedhere\]
\end{definition}

The regular Riemann--Hilbert correspondence states that $\mathrm{Sol}$ is an equivalence when restricted to the full subcategory of regular $\scrO_X(\ast D)$-connections. This correspondence can be upgraded to a complete classification of $\mathcal{C}_{dR}(X, D)$ by adding a $\mathscr{Q}$-filtration to $\mathrm{Sol}$ around each point of $D$, which we explain next. From here, we focus on the local case only, assuming that $X$ is the open unit disc in $\C$ with coordinate $z$ and $D = \{z = 0\}$. 

The key principle behind the classification is to first consider the equivalence up to change of basis by \textit{formal} power series. Each piece of a Stokes filtered local system then corresponds to a stage of the classification:
\begin{itemize}
    \item The regular portion of the singularity is determined by the local system $\mathrm{Sol}(\mathscr{M}, \nabla)$, as before.
    \item Up to change of basis by \textit{formal} power series, the irregular portion of the singularity is determined by an irregular class.
    \item The full classification is obtained by adding a Stokes filtration of the determined irregular class.
\end{itemize}

For our purposes, we will only need to refer to the classification up to formal equivalence. We briefly outline how the irregular class is obtained:

\begin{definition}
    Denote by $\widehat{\scrO}_{X, 0}$ the formal completion of $\scrO_X$ along $0$. This is a skyscraper sheaf supported at $0$, with stalk isomorphic to the ring of formal power series $\C[[z]]$. 
    The \textbf{formalization} of $(\mathscr{M}, \nabla)$ at $d$ is the $\widehat{\scrO}_{X, 0}$-connection $\mathscr{M} \otimes_{\scrO_X} \widehat{\scrO}_{X, 0}$, regarding $\widehat{\scrO}_{X, 0}$ as equipped with the connection given by the exterior derivative.
\end{definition}

Once we have passed to the formal case, we can state a major structure theorem for $\mathcal{C}_{dR}(X, D)$:

\begin{definition}
    A \textbf{local elementary model} is an $\scrO_X(\ast 0)$-connection of the form
    \begin{equation} \label{eq:LocalModel} \mathscr{M}^{el} = \bigoplus_{q \in \Phi} \mathscr{E}^q \otimes \mathscr{R}_q, \end{equation}
    where $\Phi$ is a finite family of sections of $\scrO_X(\ast 0)/\scrO_X$, $\mathscr{E}^q$ is the rank $1$ connection $(\scrO_{X}(\ast 0), d - dq)$, and $\{ \mathscr{R}_q \}_{q \in \Phi}$ is a collection of regular $\scrO_X(\ast 0)$-connections. 
    
    An $\scrO_X(\ast 0)$-connection admits a \textbf{formal model} at $d$ if its formalization at $d$ is isomorphic to the formalization of a local elementary model at $d$.
\end{definition}

\noindent
Note that $\mathscr{E}^{q_1} \cong \mathscr{E}^{q_2}$ if and only if $q_1 - q_2$ is holomorphic; thus, \Cref{eq:LocalModel} is well-defined up to isomorphism.

\begin{theorem}[Levelt--Turrittin]\label{thm:LeveltTur}
Let $(\mathscr{M}, \nabla)$ be an $\scrO_X(\ast 0)$-connection. There exists a ramification $\rho : X' \to X$ around $0$, locally of the form $z = t^k$, so that the pullback $\rho^+\mathscr{M}$ admits a formal model at $\rho^{-1}(0)$.
\end{theorem}

Using this, we can construct an irregular class from an $\scrO_X(\ast 0)$-connection through the following process:

Take $\Phi$ to be the set of indices in the decomposition \Cref{eq:LocalModel} for $\rho^+\mathscr{M}$. We then represent each element of $\Phi$ by a meromorphic function whose Laurent expansion in $t$ vanishes for terms of nonnegative degree, and take germs at $\rho^{-1}(0)$, yielding a subset of $t^{-1}\C[t^{-1}]$. This can also be regarded as a subset of $\mathbb{P}_z$, which yields a finite subcover $I(\mathscr{M})$ of $\mathcal{I}$. As multiplicities, take the dimensions of the direct summands in \Cref{eq:LocalModel}. Call the irregular class so constructed $\mathscr{T}(\mathscr{M})$.

Malgrange's form of the irregular Riemann--Hilbert correspondence is then the following statement:
\begin{theorem}[Riemann--Hilbert correspondence]\autocite{DeligneMalgrangeConnToSFLS}
    Fix an irregular class $\mathscr{T}$. The full subcategory of $\mathcal{C}_{dR}(X, 0)$ of $\scrO_X(\ast 0)$-connections with irregular class $\mathscr{T}$ is equivalent to $\mathcal{C}_B(\mathscr{T})$.
\end{theorem}

\section{Stokes filtrations as constructible sheaves}\label{sec:SF->ShFunctor}

In this section, we set out the correspondence linking the category of Stokes filtered local systems, introduced in \cref{sec:IrrClasses}, and the microlocal sheaf category of \cref{sec:SS}. As the constructions are fundamentally algebraic, with no dependence on the analytic definition of the exponential covering space, we carry out our constructions in the more general situation of a category of filtered local systems over an index sheaf. We reproduce the functor appearing in \autocites[\S~3.3]{STWZ}{Su_2025}, making minor modifications to emphasize the choices involved. We also verify that it is a full and faithful embedding, proving \Crefpart{thm:SF->ShFunctor}{thm:pt:SDDeterminesInc}.

We also address the fact that, as demonstrated in \Cref{ex:ImpossibleStokesDiagram}, some index sheaves admit no Stokes diagram in the sense of \Cref{def:StokesDiagramDefn}. To repair this deficiency, we introduce the notion of a ``weak Stokes diagram'' for an index sheaf, and show that a weak Stokes diagram is sufficient to establish an inclusion into a microlocal sheaf category. This establishes \Crefpart{thm:SF->ShFunctor}{thm:pt:WeakSDExist}.

\subsection{Filtered local systems as constructible sheaves}\label{sec:QFil-->Sh}

This section is dedicated to the following theorem, which yields \Crefpart{thm:SF->ShFunctor}{thm:pt:SDDeterminesInc} as an immediate corollary:
\begin{theorem}\label{thm:SDDeterminesQFil->Sh}
    Let $(\mathscr{Q}, \leq_\bullet)$ be an index sheaf, and denote the \'etale space of $\mathscr{Q}$ by $Q$. Let $\gamma : Q \to S^1 \times \R$ be a Stokes diagram for $(\mathscr{Q}, \leq_\bullet)$, and $\Lambda_\gamma \subset T^\infty(S^1 \times \R)$ be the Legendrian obtained by coorienting $\gamma$ downwards.\\
    There then exists a fully faithful inclusion of categories, determined by $\gamma$:
    \[ \mathscr{S}_\gamma : \mathrm{LocSys}(S^1; \mathscr{Q}, \leq_\bullet) \to \mathbf{Sh}_{\Lambda_\gamma}(S^1 \times \R_z)_0.\]
\end{theorem}
\noindent The construction of $\mathscr{S}_\gamma$ encompasses \cref{sec:ConstructQFil-->ShFunc}; in \cref{sec:FunctorAsPoset}, we describe the output of $\mathscr{S}_\gamma$ in combinatorial terms, as per \Cref{prop:ConstSheavesAsFunctors}. We verify that $\mathscr{S}_\gamma$ has the claimed properties in \cref{sec:VerifyFunctorProperties}.

\subsubsection{Construction of the functor}\label{sec:ConstructQFil-->ShFunc}

Fix a Stokes diagram $\gamma : Q \to \partial \times \R$. Let $\Lambda_\gamma$ denote the Legendrian in the real unit cotangent bundle $T^\infty( \partial\times \R)$ obtained by coorienting the image of $\gamma$ downwards. 
We then construct a functor $\mathscr{S}_\gamma : \mathrm{LocSys}(S^1; \mathscr{Q}, \leq_\bullet) \to \mathbf{Sh}_{\Lambda_\gamma}(S^1 \times \R)$.

\begin{construction}\label{con:ConstructQFil->ShFunc}
    We first define $\mathscr{S}_\gamma$'s action on objects, beginning with an object $\mathbf{V} = (V, F)$ of $\mathrm{LocSys}(S^1; \mathscr{Q}, \leq_\bullet)$. Let $\pi : S^1 \times \R \to S^1$ denote the natural projection; we will define $\mathscr{S}_\gamma(\mathbf{V})$ as a subsheaf of $\pi^{-1}V$.
    
    First, we consider the case where $\mathbb{S}(\mathscr{Q}, \leq_\bullet)$ is empty.\\
    In this case, $\gamma$'s image consists of $n$ parallel strands, where $n$ is the degree of $Q \to S^1$. $\mathscr{Q}$ is also necessarily a constant sheaf, with $n$ distinct global sections $q_1, \dots, q_n$, and the $(\mathscr{Q}, \leq_\bullet)$-filtration is just an ordinary filtration of $V$ by subsheaves $0 \subseteq F^{q_1} \subseteq F^{q_2} \subseteq \dots \subseteq F^{q_n} = V$; thus, it also has a global grading by $V = \bigoplus_{i=1}^n W_{q_i}$ which splits this filtration. We may then define
    \[ \mathscr{S}_\gamma(\mathbf{V}) = \bigoplus_{i=1}^n (\pi^{-1}W_{q_i})_{\{(\theta, z) : z > \gamma(\theta, q_i)\}}.\]

    Next, we consider the more typical case where $\mathbb{S}(\mathscr{Q}, \leq_\bullet)$ is nonempty.\\
    We may then cover $S^1$ by open subsets $\{U_\phi\}_{\phi \in \mathbb{S}(\mathscr{Q}, \leq_\bullet)}$, with $U_\phi \cap \mathbb{S}(\mathscr{Q}, \leq_\bullet) = \{\phi\}$ for every $\phi$, and each $U_\phi$ contractible.
    We then construct $\mathscr{S}_\gamma(\mathbf{V})$ locally on the open cover $\{U_\phi \times \R\}_{\phi \in \mathbb{S}(\mathscr{Q}, \leq_\bullet)}$.\\

    For each $\phi$, the Stokes condition gives a direct sum decomposition of $V|_{U_\phi}$
    \begin{equation} V|_{U_\phi} = \bigoplus_{q \in \Gamma(U_\phi; \mathscr{Q})} W_q \label{eq:StokesConditionDecomp}\end{equation}
    so that, for every non-Stokes direction $\theta \in U_\phi$ and $q \in \mathscr{Q}_\theta$,
    \[ F_\theta^q = \sum_{p \leq_\theta q} (W_p)_\theta. \]
    (Note that, as stated in \Cref{def:QFiltrations}, we only have a decomposition of the stalk $V_\phi$. However, we may extend this to a decomposition of the \textit{sheaf} $V|_{U_\phi}$ by parallel transport.)
    Then define $\mathscr{S}_{\gamma, \phi}$ on $U_\phi \times \R$:
    \begin{equation}\label{eq:ConstSheafDef} \mathscr{S}_{\gamma, \phi} =  \bigoplus_{q \in \Gamma(U_\phi; \mathscr{Q})} (\pi^{-1}W_q)_{\{z > \gamma(\theta, q)\}}. \end{equation}

    \noindent Note that $\mathscr{S}_{\gamma, \phi}$ is naturally a subsheaf of $(\pi^{-1}V)|_{U_\phi \times \R}$.

    This definition is independent of the choice of decomposition in \Cref{eq:StokesConditionDecomp}; we demonstrate this by showing that the stalks of $\mathscr{S}_{\gamma, \phi}$ depend only on $F$.\\
    Choose $(\theta, z) \in U_\phi \times \R$. 
    If $\theta$ is not a Stokes direction, we have
    \[ (\mathscr{S}_{\gamma, \phi})_{(\theta, z)} = F_\theta^q,\text{ with }q = \max \{p \in I_\theta : \gamma_\theta(p) < z\}. \]
    When $\theta$ is a Stokes direction, we necessarily have $\theta=\phi$. The stalk of $\mathscr{S}_{\gamma, \phi}$ at $(\phi, z)$ is then
    \[ \bigoplus _{\{q \in I_\theta : \gamma_\phi(q) < z\}} (W_q)_{\phi}. \]
    Under parallel transport to $\theta' \in U_\phi$ distinct from $\phi$, this space is identified with $F_{\theta'}^p$, with $p$ the maximum under $\leq_{\theta'}$ of $\{q \in I_{\theta'} : \gamma_{\theta}(q) < z\}$.
    Thus, the stalks of $\mathscr{S}_{\gamma, \phi}$ are independent of the choice of grading and depend only on the $(\mathscr{Q}, \leq_\bullet)$-filtration.
    This argument also shows that the sheaves $\{\mathscr{S}_{\gamma, \phi}\}_{\phi \in \mathbb{S}(\mathscr{Q}, \leq_\bullet)}$ agree on intersections, and thus glue to define a subsheaf $\mathscr{S}_\gamma(\mathbf{V})$ of $\pi^{-1}V$.

    We can then define $\mathscr{S}_\gamma$'s action on morphisms:\\
    Let $f : \mathbf{V} \to \mathbf{V}'$ be a morphism of Stokes filtered local systems, with underlying local systems $V, V'$. Since $f$ respects the $(\mathscr{Q}, \leq_\bullet)$-filtration, $\pi^{-1}f$ takes the subsheaf $\mathscr{S}_\gamma(\mathbf{V})$ of $\pi^{-1}(V)$ into $\mathscr{S}_\gamma(\mathbf{V}')$, and we can take $\mathscr{S}_\gamma(f)$ to be $\pi^{-1}f$'s restriction to $\mathscr{S}_\gamma(\mathbf{V})$.
\end{construction}

\subsubsection{Combinatorial description}\label{sec:FunctorAsPoset}

    For completeness, we make explicit the representation of $\mathscr{S}_\gamma(\mathbf{V})$ as a functor from a poset category, under the correspondence outlined in \cref{sec:Constructibility}. We separately describe $\mathscr{S}_\gamma(\mathbf{V})$ near a point on an arc of $\gamma$, and near a crossing of $\gamma$.

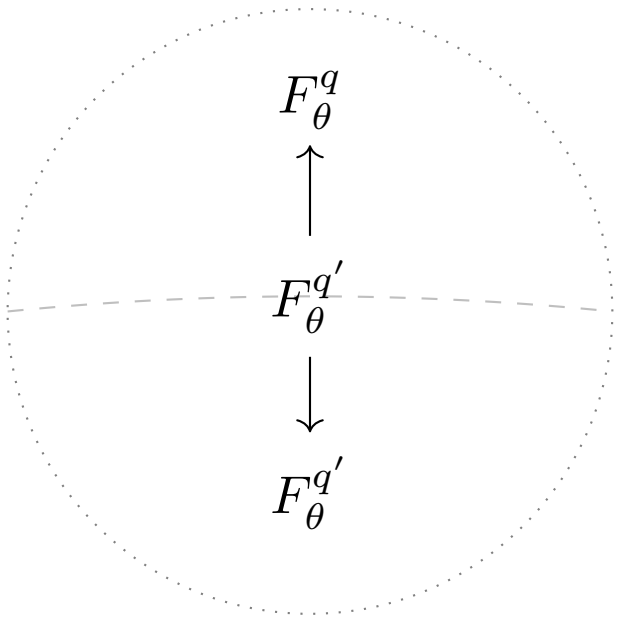
\begin{figure}[!htbp]
    \centering
        \begin{tikzpicture}[scale=1, line width=1.5pt]
        \draw[smooth, tension=0.5, thin, color=gray!50, dashed] plot[variable=\t, domain=-2:2, samples=40]
        ({\t}, {-1/40*(\t-2)*(\t+2)});
        \draw[gray, thin, dotted] (0, 0) circle (2cm);
        \draw[black, thin, ->] (0, 0.5) -- (0, 1.1);
        \draw[black, thin, ->] (0, -0.3) -- (0, -0.8);
        \node at (0, 1.4) {$F_{\theta}^q$};
        \node at (0, 0.1) {$F^{q'}_{\theta}$};
        \node at (0, -1.2) {$F^{q'}_{\theta}$};
        \end{tikzpicture}
        \caption{$\mathscr{S}_\gamma(\mathbf{V})$ near a point on an arc. }\label{fig:ArcSSCheck}
    \end{figure}

    Choose $\theta \in S^1$ not a Stokes direction, and let $q \in \mathscr{Q}_\theta$. Choose $q' \in I_\theta$ to be the maximum of the set $\{p \in \mathscr{Q}_\theta : p <_\theta q\}$. In a neighborhood of the point $(\theta, \gamma_\theta(q))$, $\mathscr{S}_\gamma(\mathbf{V})$ is the diagram in \Cref{fig:ArcSSCheck}, with all morphisms being either the identity or natural inclusions as appropriate.

    More generally, for $\theta \in S^1$ not a Stokes direction and $\varepsilon > 0$ sufficiently small, $\mathscr{S}_\gamma(\mathbf{V})$ on the strip $(\theta-\varepsilon, \theta+\varepsilon) \times \R$ is the data of a chain of inclusions
    \[ 0 \hookrightarrow F_\theta^{q_1} \hookrightarrow F_\theta^{q_2} \hookrightarrow \dots \hookrightarrow F_\theta^{q_k} = V_\theta, \]
    with each inclusion factoring through the diagram in \Cref{fig:ArcSSCheck}.\\

    Now suppose we are in the neighborhood of a crossing $(\theta, z)$ of $n$ strands of $\gamma$. Choose $\varepsilon$ sufficiently small so that $(\theta - \varepsilon, \theta + \varepsilon)$ contains no Stokes directions besides $\theta$; let $\theta_{\pm} = \theta \pm \varepsilon/2$. Label the strands crossing at $(\theta, z)$ by $q_1, \dots, q_n$ so that $q_1 <_{\theta_-} \dots <_{\theta_-} q_n$. As a consequence of the existence of a smooth Stokes diagram, the ordering under $<_{\theta_+}$ is then the opposite. 
    
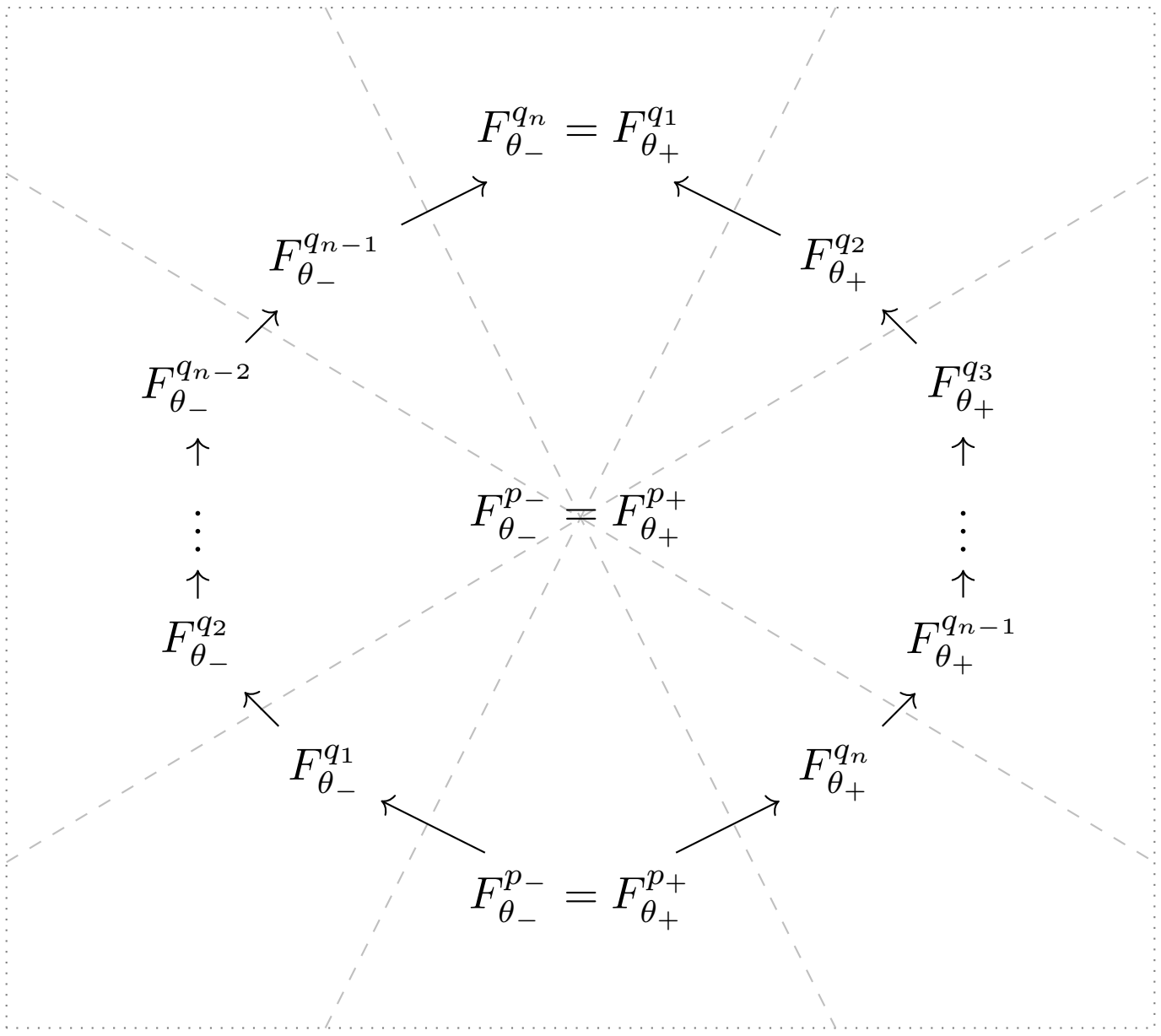
\begin{figure}[!htbp]
    \centering
        \begin{tikzpicture}[scale=1, line width=1.5pt]
        \draw[gray, thin, dotted] (-4.5, 0) rectangle (4.5, 8);
        \draw[smooth, tension=0.5, thin, color=gray!50, dashed] plot[variable=\t, domain=-4.5:4.5, samples=40]
        ({\t}, {4 + 0.6*\t});
        \draw[smooth, tension=0.5, thin, color=gray!50, dashed] plot[variable=\t, domain=-4.5:4.5, samples=40]
        ({\t}, {4 - 0.6*\t});
        \draw[smooth, tension=0.5, thin, color=gray!50, dashed] plot[variable=\t, domain=-2:2, samples=40]
        ({\t}, {4 - 2*\t});
        \draw[smooth, tension=0.5, thin, color=gray!50, dashed] plot[variable=\t, domain=-2:2, samples=40]
        ({\t}, {4 + 2*\t});
        \node (bot) at (0, 1) {$F_{\theta_-}^{p_-} = F_{\theta_+}^{p_+}$};
        \node (cross) at (0, 4) {$F_{\theta_-}^{p_-} = F_{\theta_+}^{p_+}$};
        \node (top) at (0, 7) {$F_{\theta_-}^{q_n} = F_{\theta_+}^{q_1}$};
        \node (leftlow) at (-2, 2) {$F_{\theta_-}^{q_1}$};
        \node (leftlowmid) at (-3, 3) {$F_{\theta_-}^{q_2}$};
        \node (left) at (-3, 4) {$\vdots$};
        \node (lefthighmid) at (-3, 5) {$F_{\theta_-}^{q_{n-2}}$};
        \node (lefthigh) at (-2, 6) {$F_{\theta_-}^{q_{n-1}}$};
        \node (rightlow) at (2, 2) {$F_{\theta_+}^{q_n}$};
        \node (rightlowmid) at (3, 3) {$F_{\theta_+}^{q_{n-1}}$};
        \node (right) at (3, 4) {$\vdots$};
        \node (righthighmid) at (3, 5) {$F_{\theta_+}^{q_3}$};
        \node (righthigh) at (2, 6) {$F_{\theta_+}^{q_2}$};
        \draw[black, thin, ->] (bot) -- (rightlow);
        \draw[black, thin, ->] (rightlow) -- (rightlowmid);
        \draw[black, thin, ->] (rightlowmid) -- (right);
        \draw[black, thin, ->] (right) -- (righthighmid);
        \draw[black, thin, ->] (righthighmid) -- (righthigh);
        \draw[black, thin, ->] (righthigh) -- (top);
        \draw[black, thin, ->] (bot) -- (leftlow);
        \draw[black, thin, ->] (leftlow) -- (leftlowmid);
        \draw[black, thin, ->] (leftlowmid) -- (left);
        \draw[black, thin, ->] (left) -- (lefthighmid);
        \draw[black, thin, ->] (lefthighmid) -- (lefthigh);
        \draw[black, thin, ->] (lefthigh) -- (top);
        \end{tikzpicture}
        \caption{$\mathscr{S}_\gamma(\mathbf{V})$ near a crossing point.}\label{fig:CrossingSSCheck}
\end{figure}

    Let $p_{\pm} = \max_{<_{\theta_{\pm}}} \{p \in I_{\theta_{\pm}} : \gamma_{\theta_{\pm}}(p) < z\}$. Then $\mathscr{S}_\gamma(\mathbf{V})$ is represented by the diagram depicted in \Cref{fig:CrossingSSCheck} near $(\theta, z)$. We omit the morphisms from the $0$-stratum; all are either the identity or an inclusion of vector spaces. We also omit the $1$-strata, as all are the same as in the non-crossing case. The spaces $F_{\theta_-}^{p_-}$ and $F_{\theta_+}^{p_+}$ are identified by parallel transport, as are $F_{\theta_-}^{q_n}$ and $F_{\theta_+}^{q_1}$; this is a consequence of the Stokes condition.

\subsubsection{Verification of properties}\label{sec:VerifyFunctorProperties}
We now set out to verify the properties of $\mathscr{S}_\gamma$ claimed in \Cref{thm:SDDeterminesQFil->Sh}.

\begin{theorem}
    Let $\Lambda_\gamma$ denote the Legendrian lift of $\gamma$ given by the downward coorientation. The functor $\mathrm{LocSys}(S^1; \mathscr{Q}, \leq_\bullet) \to \mathbf{Sh}(S^1 \times \R)$ of \Cref{con:ConstructQFil->ShFunc} takes values in $\mathbf{Sh}_{\Lambda_\gamma}(S^1\times \R)_0$.
\end{theorem}
\begin{proof}
    Fix a $(\mathscr{Q}, \leq_\bullet)$-filtered local system $\mathbf{V} = (V, F)$. It is already clear that $\mathscr{S}_\gamma(\mathbf{V})$ has trivial stalks for $z$ sufficiently negative; we need only check the singular support condition. It suffices to check this locally, using the open cover $\{U_\phi \times \R\}_{\phi \in \mathbb{S}(\mathscr{Q}, \leq_\bullet)}$, with $U_\phi$ defined as in \Cref{con:ConstructQFil->ShFunc}.
    By additivity of singular support, it suffices to prove that the sheaf $(W_q)_{\{z > \gamma(\theta, q)\}}$ has singular support in the downward conormal to $\{(\theta, \gamma(\theta, q))\}$, which is precisely the case of \Cref{ex:SingSuppExamples}. Thus, $SS_\infty(\mathscr{S}_\gamma(\mathbf{V})) \subseteq \Lambda_\gamma$.
\end{proof}

\begin{theorem}
    The functor $\mathscr{S}_\gamma : \mathrm{LocSys}(S^1; \mathscr{Q}, \leq_\bullet) \to \mathbf{Sh}_{\Lambda_\gamma}(S^1 \times \R)_0$ defined in \Cref{con:ConstructQFil->ShFunc} is a fully faithful embedding of categories.
\end{theorem}
\begin{proof}
Let $\mathbf{V} = (V, F)$ and $\mathbf{V}' = (V', F')$ be two $(\mathscr{Q}, \leq_\bullet)$-filtered local systems.

A section $f$ of $\shfHom_{\mathscr{Q}}(\mathbf{V}, \mathbf{V}')$ over $U \subseteq S^1$ is nothing more than a local morphism of the underlying local systems $V|_U \to V'|_U$ which respects the $(\mathscr{Q}, \leq_\bullet)$-filtration on stalks. Therefore, the same argument that shows functoriality also shows that $\mathscr{S}_\gamma$ induces a morphism of sheaves on $S^1$
\begin{equation} \label{eq:FunctorOnShfHom} \mathscr{S}_\gamma^{\shfHom} : \shfHom_{\mathscr{Q}}(\mathbf{V}, \mathbf{V}') \to \pi_\ast \shfHom_{\mathbf{Sh}(S^1 \times \R)}(\mathscr{S}_\gamma(\mathbf{V}), \mathscr{S}_\gamma(\mathbf{V}')). \end{equation}
\noindent We will then show that $\mathscr{S}_\gamma^{\shfHom}$ is an isomorphism of sheaves; full faithfulness of $\mathscr{S}_\gamma$ follows by taking global sections.

The key observation is that, for $a \in \R$ so that $S^1 \times \{a\}$ lies above all strands of the Stokes diagram, restriction of $\mathscr{S}_\gamma(\mathbf{V})$ to $S^1 \times \{a\}$ recovers $V$ exactly. Restriction to $S^1 \times \{a\}$ then defines a map
\[ \mathscr{G} : \pi_\ast\shfHom_{\mathbf{Sh}(S^1\times \R)}(\mathscr{S}_\gamma(\mathbf{V}), \mathscr{S}_\gamma(\mathbf{V}')) \to \shfHom_{\mathbf{Sh}(S^1)}(V, V'). \]
We immediately have that $\mathscr{G} \circ \mathscr{S}_\gamma^{\shfHom}$ is the identity.

That $\mathscr{G}$ is a right inverse will follow once we show that the image of $\mathscr{G}$ lies in $\shfHom_{\mathscr{Q}}(\mathbf{V}, \mathbf{V}')$, the subsheaf consisting of morphisms respecting the Stokes filtration wherever it is defined. We do this stalk-by-stalk, using the description of constructible sheaves as functors from a poset category discussed in \cref{sec:Constructibility}. In all cases, the result will follow from the following simple lemma:

\begin{lemma}\label{lem:Filtration}
Let $f : X \to Y$ be a morphism of vector spaces, with $A \subseteq X$ and $B \subseteq Y$. The existence of a commutative diagram
\[\begin{tikzcd}
	X & Y \\
	A & B
	\arrow["f"{description}, from=1-1, to=1-2]
	\arrow[hook, from=2-1, to=1-1]
	\arrow[from=2-1, to=2-2]
	\arrow[hook, from=2-2, to=1-2]
\end{tikzcd}\]
implies that $f(A) \subseteq B$.
\end{lemma}
\begin{proof}
$f|_A$ is the map $A \hookrightarrow X \to Y$; since it agrees with $A \to B \hookrightarrow Y$, the image of $f|_A$ lies in the image of $B \hookrightarrow Y$.
\end{proof}

Let $\theta \in S^1 \setminus \mathbb{S}(\mathscr{Q}, \leq_\bullet)$, and choose a germ $f \in \pi_\ast \shfHom_{\mathbf{Sh}(S^1 \times \R)}(\mathscr{S}_\gamma(\mathbf{V}), \mathscr{S}_\gamma(\mathbf{V}'))_\theta$. Represent $f$ by a local morphism $\mathscr{S}_\gamma(\mathbf{V}) \to \mathscr{S}_\gamma(\mathbf{V}')$ over $U \times \R$, $U$ an open neighborhood of $\theta$ chosen to contain no Stokes directions.

As per \cref{sec:FunctorAsPoset}, $\mathscr{S}_\gamma(\mathbf{V})$ and $\mathscr{S}_\gamma(\mathbf{V}')$ correspond to the chains of inclusions of levels of the Stokes filtration, and $f$ corresponds to a morphism of diagrams:
\[\begin{tikzcd}
	{F^{q_{n}}_\theta = V_\theta} && {F'^{q_{n}}_\theta = V'_\theta} \\
	{F^{q_{n-1}}_\theta} && {F'^{q_{n-1}}_\theta} \\
	\vdots && \vdots \\
	{F_\theta^{q_1}} && {F'^{q_1}_\theta} \\
	0 && 0
	\arrow[from=1-1, to=1-3]
	\arrow[hook, from=2-1, to=1-1]
	\arrow[from=2-1, to=2-3]
	\arrow[hook, from=2-3, to=1-3]
	\arrow[hook, from=3-1, to=2-1]
	\arrow[hook, from=3-3, to=2-3]
	\arrow[hook, from=4-1, to=3-1]
	\arrow[from=4-1, to=4-3]
	\arrow[hook, from=4-3, to=3-3]
	\arrow[hook, from=5-1, to=4-1]
	\arrow[from=5-1, to=5-3]
	\arrow[hook, from=5-3, to=4-3]
\end{tikzcd}\]
    $\mathscr{G}(f)$ is then the morphism between the top levels of the filtration; the fact that it preserves the Stokes filtration at $\theta$ then follows immediately from \Cref{lem:Filtration}.
\end{proof}

\subsection{Weak Stokes diagrams}\label{sec:WeakStokesDiagram}

As can be seen from \Cref{ex:ImpossibleStokesDiagram}, certain index sheaves may not admit a Stokes diagram in the strict sense of \Cref{def:StokesDiagramDefn}. We thus make the following definition:

\begin{definition}\label{def:WeakStokesDiagramDefn}
    Let $(\mathscr{Q}, \leq_\bullet)$ be an index sheaf on $S^1$ with \'etale space $Q$, and fix an identification $S^1 \cong \R/2\pi\Z$.
    
    A map of fiber bundles $\gamma : Q \to S^1 \times \R$ is a \textbf{weak Stokes diagram} for $(\mathscr{Q}, \leq_\bullet)$ if there exists a disjoint collection of open subsets $\{U_\psi\}_{\psi \in \mathbb{S}(\mathscr{Q}, \leq_\bullet)}$ of $S^1$ so that:
    \begin{enumerate}
        \item For all $\psi \in \mathbb{S}(\mathscr{Q}, \leq_\bullet)$, $U_\psi \cap \mathbb{S}(\mathscr{Q}, \leq_\bullet) = \{\psi\}$;
        \item Outside of any $U_\psi$, $\gamma$ is a Stokes diagram (i.e. an inclusion of ordered fiber bundles over $S^1$);
        \item On each strip $U_\psi \times \R$, $\gamma$ is isotopic to a positive braid diagram for a reduced word of $\sigma_\psi$, where $\sigma_\psi$ is the unique permutation so that $\leq_{\psi + \varepsilon} = (\leq_{\psi - \varepsilon})_{\sigma_\psi}$ for sufficiently small $\varepsilon > 0$. \qedhere
    \end{enumerate}
\end{definition}

It is plain that every index sheaf admits a weak Stokes diagram. For this section, we will refer to the object defined in \Cref{def:StokesDiagramDefn} as a \textbf{strong Stokes diagram}, to emphasize the distinction. Should a strong Stokes diagram exist for an index sheaf, it is a weak Stokes diagram as well.

The remainder of this section is dedicated to proving \Crefpart{thm:SF->ShFunctor}{thm:pt:WeakSDExist}. As in the previous section, we actually prove the analogous statement for local systems filtered by an index sheaf, which we state now.
\begin{theorem}\label{thm:WeakSDQFil->Sh}
    Let $(\mathscr{Q}, \leq_\bullet)$ be an index sheaf, and $\gamma$ a weak Stokes diagram. There exists a full and faithful inclusion
    \[ \mathscr{S}_\gamma^w : \mathrm{LocSys}(S^1; \mathscr{Q}, \leq_\bullet) \to \mathbf{Sh}_{\Lambda_\gamma}(S^1 \times \R_z)_0. \]
\end{theorem}

Our strategy is to define a new partial ordering $\leq'_\bullet$ on $\mathscr{Q}$ using $\gamma$; by construction, $\gamma$ will then be a strong Stokes diagram for $(\mathscr{Q}, \leq'_\bullet)$. \Cref{thm:SDDeterminesQFil->Sh} then provides an inclusion of categories
    \[ \mathrm{LocSys}(S^1; \mathscr{Q}, \leq'_\bullet) \hookrightarrow \mathbf{Sh}_{\Lambda_\gamma}(S^1 \times \R). \]
Using the lemmas on partial flags proved in \cref{sec:LinearAlgebra}, we then show that $\mathrm{LocSys}(S^1; \mathscr{Q}, \leq_\bullet)$ is equivalent to $\mathrm{LocSys}(S^1; \mathscr{Q}, \leq'_\bullet)$, proving the theorem.

\begin{proof}[Proof of \Cref{thm:WeakSDQFil->Sh}]
Let $\gamma$ be a weak Stokes diagram for $(\mathscr{Q}, \leq_\bullet)$. Let $\{U_\psi\}_{\psi \in \mathbb{S}(\mathscr{Q}, \leq_\bullet)}$ be a collection of open sets satisfying the conditions of \Cref{def:WeakStokesDiagramDefn}. By isotopy invariance of the microlocal sheaf category, we may assume that for each $\psi$, $\gamma \cap U_\psi$ is a braid diagram for a reduced word for $\sigma_\psi$, the permutation of the strands determined by the change in ordering on $\leq_\bullet$ at $\psi$.

Then define a partial order $\leq'_\bullet$ on $\mathscr{Q}$ using $\gamma$. Specifically, for $\theta \in S^1$ and $p, q \in \mathscr{Q}_\theta$, define
\[ p \leq'_\theta q \text{ if and only if } \gamma(p) < \gamma(q) \text{ or } p = q. \]

$(\mathscr{Q}, \leq'_\bullet)$ is then an index sheaf, for which $\gamma$ is a strong Stokes diagram by construction. \Cref{thm:SDDeterminesQFil->Sh} then gives an inclusion of categories
\[ \mathscr{S}_\gamma : \mathrm{LocSys}(S^1; \mathscr{Q}, \leq'_\bullet) \to \mathbf{Sh}_{\Lambda_\gamma}(S^1 \times \R). \]

We now show that $\mathrm{LocSys}(S^1; \mathscr{Q}, \leq'_\bullet)$ is in fact equivalent to $\mathrm{LocSys}(S^1; \mathscr{Q}, \leq_\bullet)$.
Let $(V, F)$ be a $(\mathscr{Q}, \leq_\bullet)$-filtered local system on $S^1$. We then produce a $(\mathscr{Q}, \leq'_\bullet)$-filtration $\mathscr{A}(F)$ on $V$.
First, at $\theta \in S^1$ not contained in any $U_\psi$, $\leq_\bullet$ and $\leq'_\bullet$ are the same partial ordering; we may then define $\mathscr{A}(F)_\theta = F_\theta$.
Now suppose $\theta \in U_\psi$ for some Stokes direction $\psi$ of $(\mathscr{Q}, \leq_\bullet)$. Choose a reduced word $s_{i_1}\dots s_{i_k}$ for $\sigma_\psi$ so that $\gamma$ is a positive braid diagram for this word. There are then finitely many Stokes directions $\theta_1 < \theta_2 < \dots < \theta_k$ of $(\mathscr{Q}, \leq'_\bullet)$ in $U_\psi$. At $\theta_j$, the ordering $\leq'_\bullet$ changes by the permutation $s_{i_j}$.

Choose $\theta_-, \theta_+ \in U_\psi$ so that $\theta_- < \theta_1$ and $\theta_+ > \theta_k$. By \Cref{prop:StokesCond<-->RelPos}, $F_{\theta_-}$ and $F_{\theta_+}$ are a pair of partial flags on $V_\psi$ in relative position $\sigma_\psi$. By \Cref{cor:FactorRelPos}, there exists a uniquely defined sequence of partial flags
\[ F_{\theta_-} = F_0 \xrightarrow{s_{i_1}} F_1 \xrightarrow{s_{i_2}} \cdots \xrightarrow{s_{i_k}} F_k = F_{\theta_+}. \]
We may then define $\mathscr{A}(F)$ on $U_\psi$ as follows:
\[ \mathscr{A}(F)_\theta = \begin{cases} F_{\theta_-} = F_0 & \text{if $\theta < \theta_1$}\\F_j & \text{if $\theta \in (\theta_{j}, \theta_{j+1})$ for $j \in \{1, \dots, k-1\}$} \\ F_{\theta_+} = F_k & \text{if $\theta > \theta_k$}. \end{cases}\]
\Cref{prop:StokesCond<-->RelPos} then guarantees that the Stokes condition is satisfied at all $\theta_j$, and $(V, \mathscr{A}(F))$ is a $(\mathscr{Q}, \leq'_\bullet)$-filtered local system.

Given two $(\mathscr{Q}, \leq_\bullet)$-filtered local systems $(V, F)$ and $(V', F')$, \Cref{lem:RelPosFactoringIsFunctorial} then guarantees that a morphism $V \to V'$ sending $F$ into $F'$ also sends $\mathscr{A}(F)$ into $\mathscr{A}(F')$. Thus, the above construction defines a faithful functor 
\[ \mathscr{A} : \mathrm{LocSys}(S^1; \mathscr{Q}, \leq_\bullet) \to \mathrm{LocSys}(S^1; \mathscr{Q}, \leq'_\bullet). \]
Since all filtrations appearing in $F$ also appear in $\mathscr{A}(F)$, this functor is also full and essentially surjective. 

The functor $\mathscr{S}_\gamma^w$ of the theorem is then $\mathscr{S}_\gamma \circ \mathscr{A}$.
\end{proof}

\section{$r$-Characteristic varieties}\label{sec:ChIntro}
We now change subject and begin to approach the results in \Cref{thm:MainTheorem}. We wish to produce, from an $\scrO_X(\ast D)$-connection $\mathscr{M}$, a Legendrian in a contact $3$-manifold which recovers the Stokes diagram of $\mathscr{M}$, thus removing the choice involved in the constructions of \cref{sec:SF->ShFunctor}. A necessary step in constructing this object is to identify a symplectic or contact object associated to a meromorphic connection which encodes its set of exponential factors $\Phi$. For this purpose, we use the $r$-characteristic varieties, first introduced in \autocite{Laurent}. We follow the presentation of \autocite{Sabbahlong}, with occasional references to \autocite{Sabbahshort} for algebraic details or coordinate presentations. 
As a technical note, in its original definition the $r$-characteristic variety is constructed from a $\mathscr{D}_X$-module, which is a more general notion than an $\scrO_X(\ast D)$-connection; the relationship between them is discussed in \Cref{rmk:DModules}.
Though we will only use the case for Riemann surfaces, we stress that the $r$-characteristic varieties extend naturally to complex manifolds of arbitrary dimension, providing an avenue for extending this work to higher dimensions.

\subsection{Properties of $Ch_{Y, r}$}

Let $X$ denote a complex manifold and $Y \subset X$ a smooth hypersurface. $T^\ast N_YX$ is equipped with the following structures:
\begin{enumerate}
    \item Two holomorphic differential forms: the canonical symplectic form $\omega_\C$ and the tautological $1$-form $\lambda_{\C}$. (We denote by $\omega_\R$ and $\lambda_\R$ their real parts.)
    \item $\C^\times$-actions on both the normal and cotangent fibers, denoted by $\mu_N$ and $\mu_T$, respectively, as well as a $\C^\times$-action $\mu_r$ for each $r \in \Q_{>0}$ interpolating these. Denoting by $\mathbf{y}$ coordinates for $Y$, $x$ a coordinate on the fibers of $N_YX$, and $\boldsymbol{\eta}, \xi$ the corresponding cotangent coordinates, $\mu_r$ is defined by
    \[ \mu_r : t \cdot (x,  \mathbf{y}, \xi, \boldsymbol{\eta}) \mapsto (t^{-n}x, \mathbf{y}, t^{m+n}\xi, t^n\boldsymbol{\eta}) \text{ for $r = \frac{m}{n}$}. \]
    \item A function $\Theta : T^\ast N_YX \to \C$ obtained by contracting $\omega_\C$ with the vector fields associated to $\mu_N$ and $\mu_T$. In the above coordinates, this takes the form
    \[ \Theta(x, \mathbf{y}, \xi, \boldsymbol{\eta}) = x\xi. \]
    \item The natural projection $p : T^\ast N_Y X \to N_YX$. \qedhere
\end{enumerate}
Now let $(\mathscr{M}, \nabla)$ be an $\scrO_X(\ast Y)$-connection. For every $r \in \Q_{>0}$, we obtain a complex analytic subset $Ch_{Y, r}(\mathscr{M}, \nabla) \subset T^\ast N_YX$, known as the \textbf{$r$-characteristic variety} associated to $(\mathscr{M}, \nabla)$. (This object is denoted $\Sigma^{(r)}_{T^\ast_Y X}$ in \autocite{Laurent}).
The following properties of the $r$-characteristic variety will be useful to us:

\begin{proposition}
\label{rmk:ChFacts}
$Ch_{Y, r}(\mathscr{M})$ satisfies the following properties:
\begin{enumerate}
\item \autocite[Cor.~4.1.2]{Laurent} $Ch_{Y, r}(\mathscr{M}, \nabla)$ is a holomorphic Lagrangian.
\item \autocite[\S~4.14]{Sabbahshort} $Ch_{Y, r}$ is additive, in the sense that if there is an exact sequence
\[ 0 \to (\mathscr{M}_1, \nabla_1) \to (\mathscr{M}, \nabla) \to (\mathscr{M}_2, \nabla_2) \to 0,\]
then
\[ Ch_{Y, r}(\mathscr{M}, \nabla) = Ch_{Y, r}(\mathscr{M}_1, \nabla_1) \cup Ch_{Y, r} (\mathscr{M}_2, \nabla_2).\] \label{rmk:pt:ChAdditive}
\item \autocite[Cor.~4.13]{Sabbahshort} $Ch_{Y, r}(\mathscr{M}, \nabla)$ is invariant under formal isomorphism; in particular, when $X$ is a Riemann surface, $Ch_{Y, r}(\mathscr{M}, \nabla) $ depends only on the formal decomposition of $(\mathscr{M}, \nabla) $ provided by \Cref{thm:LeveltTur}. \label{rmk:pt:ChDependsOnHukTur}
\item \autocite[\S~3.2]{Laurent} $Ch_{Y, r}(\mathscr{M}, \nabla) $ is conic for the $\C^\times$-action $\mu_r$.
\item \autocite[Ch.~1~Prop.~3.1.1]{Sabbahlong} We let $Ch'_{Y, r}(\mathscr{M}, \nabla)$ denote the union of those irreducible components of $Ch_{Y, r}(\mathscr{M}, \nabla)$ which are not conic under the $(\C^\times)^2$-action $(\mu_T, \mu_N)$. We then have
\[ Ch'_{Y, r}(\mathscr{M}, \nabla) = \Theta^{-1}(\C^\times) \cap Ch_{Y, r}(\mathscr{M}, \nabla), \]
and $Ch'_{Y, r}(\mathscr{M}, \nabla)$ is a complex submanifold of $\Theta^{-1}(\C^\times)$. \label{rmk:pt:PrimedCh}
\end{enumerate}
\end{proposition}

\noindent
The open subset $Ch'_{Y, r}(\mathscr{M})$ will be what we are most concerned with for the remainder of this article.

\subsubsection{Representation in coordinates}
We also have the following propositions allowing us to explicitly write down $Ch'_{Y, r}(\mathscr{M}, \nabla)$ in coordinates. We state them in the case where $\dim X = 1$; as stated in \autocite{Sabbahshort}, they apply to $X$ of complex dimension $2$; however, the proofs carry over exactly to the Riemann surface case. (In particular, the hypothesis that $(\mathscr{M}, \nabla)$ admits a ``good formal structure'' is a higher-dimensional version of the conclusion of \Cref{thm:LeveltTur}.)
For brevity, in this section we abuse notation and typically denote the $\scrO_X(\ast Y)$-connection $(\mathscr{M}, \nabla)$ simply by $\mathscr{M}$.

\begin{proposition}\autocite[Lem.~4.21]{Sabbahshort}\footnote{Contains a typo corrected in the proof of \autocite[Ch.~1~Lem.~3.2.5]{Sabbahlong}.} \label{prop:ChExplicitCoordsNonRamified}
Suppose that $\dim X = 1$ and $Y$ consists of a single point. Choose a local coordinate $x$ vanishing at $Y$.  Let $u(x)$ be a holomorphic function defined near $Y$ with $u(0) \neq 0$, choose $m \in \N_{>0}$, and let $\phi(x)$ be the meromorphic function $\phi(x) = u(x)x^{-m}$. Let $\mathscr{E}^\phi$ denote the rank $1$ $\scrO_X(\ast Y)$-connection $(\scrO_X(\ast Y), d-d\phi)$, and $\mathscr{R}$ an $\scrO_X(\ast Y)$-connection with a regular singularity at $Y$. Let $\mathscr{M} = \mathscr{E}^\phi \otimes \mathscr{R}$.
Then $Ch'_{Y, r}(\mathscr{M})$ is empty for $r \neq m$, and
\[ Ch'_{Y, m}(\mathscr{M}) = \{(x, \xi) \in T^\ast N_YX: x\xi \neq 0, x^{m+1}\xi + mu(0) = 0\}, \]
with $x$ identified with the induced normal coordinate on $N_YX$ and $\xi$ its corresponding cotangent coordinate.
\end{proposition}
This proposition, in conjunction with \Cref{thm:LeveltTur} and \cref{rmk:pt:ChAdditive,rmk:pt:ChDependsOnHukTur} of \Cref{rmk:ChFacts}, completely determines $Ch_{Y, r}'(\mathscr{M})$ for all $r$ in the case where $\mathscr{M}$'s exponential factors all have integer slope. (Equivalently, where no pullback is required to achieve the formal decomposition in \Cref{thm:LeveltTur}.)\\
In order to achieve such a decomposition in general, we apply the following:

\begin{proposition}\autocite[Prop.~4.17]{Sabbahshort} \label{prop:BehaviorUnderCoverings}
Let $\rho : X' \to X$ be a cyclic covering of complex manifolds of degree $q$, ramified along a smooth hypersurface $Y$. Set $Y' = \rho^{-1}(Y)$; we get a corresponding cyclic covering $\rho' : N_{Y'}X' \to N_YX$, and morphisms
\[\begin{tikzcd}
	{T^\ast N_{Y'}X'} & {{\rho'}^\ast T^\ast N_YX} & {T^\ast N_YX}
	\arrow["{\varpi := T^\ast \rho'}", from=1-2, to=1-1]
	\arrow["{\widetilde{\rho}}"', from=1-2, to=1-3]
\end{tikzcd}\]
Then, for any $\scrO_X(\ast Y)$-connection $\mathscr{M}$ and $r \in \Q_{>0}$, we have
\[ Ch'_{Y', qr}(\rho^+\mathscr{M}) = \varpi\widetilde{\rho}^{-1}Ch'_{Y, r}(\mathscr{M}). \]
\end{proposition}
\begin{remark}\label{rmk:RamificationCoords}
It will be helpful when applying this proposition later to have coordinate descriptions of its objects.

Suppose $X$ and $X'$ are Riemann surfaces, and $Y, Y'$ both consist of a single point. We choose local coordinates $\zeta$ on $X'$ and $x$ on $X$ so that $\rho$ takes the form $x = \zeta^q$. We identify $x$ and $\zeta$ with the induced normal coordinates on $N_YX$ and $N_{Y'}X'$, so that $\rho'$ has the same coordinate description as $\rho$.
We denote by $\xi$ and $\eta$ the cotangent coordinates corresponding to $x$ and $\zeta$, respectively, so that $T^\ast N_{Y'}X'$ has coordinates $(\zeta, \eta)$, $T^\ast N_YX$ has coordinates $(x, \xi)$, and $\rho'^\ast T^\ast N_YX$ has coordinates $(\zeta, \xi)$.

$\widetilde{\rho} : {\rho'}^\ast T^\ast N_YX \to T^\ast N_YX$ is just the original map $\rho'$ on the base, and the identity on fibers. In coordinates:
\[ \widetilde{\rho} : x = \zeta^q, \xi=\xi. \]
$\varpi : \rho'^\ast T^\ast N_YX \to T^\ast N_{Y'}X'$ is a map of fiber bundles on $N_{Y'}X'$, sending $T^\ast_{\rho'(\zeta, \mathbf{y'})} N_YX$ to $T^\ast_{(\zeta, \mathbf{y'})} N_{Y'}X'$. On fibers, it is the following map:
\[ \eta = q\zeta^{q-1}\xi. \]
We note that away from $\{\zeta = 0\}$, $\varpi$ is an isomorphism of complex manifolds.
\end{remark}

\begin{proposition}\label{prop:ChExplicitCoords}
    Let $\mathscr{M}$ be a rank $1$ $\scrO_X(\ast Y)$-connection with a single exponential factor $\phi = u(x)x^{-m}$, with $u$ holomorphic, $u(0) \neq 0$, and $m = p/q \in \Q_{>0}$. Then $Ch'_{Y, r}(\mathscr{M})$ is empty for $r \neq m$, and $Ch'_{Y, m}(\mathscr{M})$ is parametrized by $\C^\times_{\zeta}$ under the map
    \[ x = \zeta^q, \xi = \frac{-mu(0)}{\zeta^{p+q}}. \]
    Thus, $Ch'_{Y, m}(\mathscr{M})$ is the following subset of $T^\ast N_Y X$:
    \[ Ch'_{Y, m}(\mathscr{M}) = \{(x, \xi) : x\xi \neq 0, x^{m+1}\xi + mu(0) = 0\text{ for some choice of branch of $x^{m+1}$}\}. \]
\end{proposition}
\begin{proof}
    Pull $\mathscr{M}$ back under a degree $q$ ramification $\rho : X' \to X$, with expression in coordinates
    $x = \zeta^q$. $\rho^+\mathscr{M}$ then has the single exponential factor $\phi(\zeta) = u(\zeta^q)\zeta^{-p}$. 
    Using the coordinates of \Cref{rmk:RamificationCoords}, we then have by \Cref{prop:ChExplicitCoordsNonRamified}
    \[ Ch'_{Y', p}(\rho^+\mathscr{M}) = \{\zeta\eta \neq 0, {\zeta}^{p+1}\eta + pu(0)= 0\}; \]
    and $Ch'_{Y', r}(\rho^+\mathscr{M})$ empty for all other $r$.
    We view $Ch'_{Y', p}(\rho^+\mathscr{M})$ as parametrized by $\C^\times_\zeta$, under the map $\eta = -pu(0)\zeta^{-(p+1)}$.
    Then, by \Cref{prop:BehaviorUnderCoverings}, $Ch'_{Y, r}(\mathscr{M})$ is empty when $r \neq p/q$, and we have
    \begin{align*}
        Ch'_{Y, m}(\mathscr{M}) &= \rho'(\varpi^{-1}(Ch'_{Y', p}(\rho^+\mathscr{M}))).
    \end{align*} 

    Following the parametrization of $Ch'_{Y', p}(\rho^+ \mathscr{M})$ by $\zeta$ under this map, we obtain that $Ch'_{Y, m}(\mathscr{M})$ is parametrized by $x = \zeta^q, \xi = -mu(0)\zeta^{-p-q}$.
\end{proof}

\begin{remark}\label{rmk:GetChCoords}
We now have what was desired: \cref{rmk:pt:ChAdditive,rmk:pt:ChDependsOnHukTur} of \Cref{rmk:ChFacts} and \Cref{prop:ChExplicitCoords} are enough to construct $Ch'_{Y, r}(\mathscr{M})$ for any $r$. More specifically, we get a surjective map from the set of exponential factors of $\mathscr{M}$ of slope $r$ to the set of connected components of $Ch'_{Y, r}$. Two exponential factors are sent to the same component if they have the same leading term.
\end{remark}
This discussion implies as an immediate corollary a strengthening of \Crefpart{rmk:ChFacts}{rmk:pt:ChDependsOnHukTur}.

\begin{corollary}\label{cor:ChExpFactorsConnComponents}
    $Ch_{Y, r}'(\mathscr{M})$ is determined entirely by $\mathscr{M}$'s irregular class. In the case where all exponential factors are monomial, there is a 1-to-1 correspondence between connected components of $Ch'_{Y, r}(\mathscr{M})$ and exponential factors of $\mathscr{M}$ with slope $r$.
\end{corollary}

\subsection{Quotients of $Ch_{Y, r}'(\mathscr{M})$}

The $\R_{>0}$-quotient of $Ch_{Y, r}'(\mathscr{M})$ has already been considered in \autocite[Ch.~1~\S~3.4]{Sabbahlong}; we reproduce those constructions here.
\begin{definition}\label{def:EspaceDeStokes}
The $\C^\times$-action $\mu_r$ induces an $\R_{>0}$-action, which we denote $u_r$; define the \textbf{Stokes space of slope $r$}, $St_{Y, r}(\mathscr{M})$, to be the quotient $Ch_{Y, r}'(\mathscr{M}) / \R_{>0}$. 
We define the \textbf{total Stokes space} $St_{Y}(\mathscr{M})$ to be the disjoint union 
\[ \bigsqcup_{r \in \Q_{>0}} St_{Y, r}(\mathscr{M}).\qedhere \]
\end{definition}

$p$ and $\Theta$ induce maps $Sp : St_{Y, r} \to (N_YX \setminus Y) / \R_{>0} \cong \partial$ and $S\Theta : St_{Y, r} \to \C^\times / \R_{>0} \cong S^1$; the resulting map $(Sp, S\Theta) : St_{Y, r}(\mathscr{M}) \to \partial \times S^1$ is finite onto its image. In \autocite{Sabbahlong}, $St_{Y, r}(\mathscr{M})$ is referred to as the \textit{espace de Stokes d\'{e}ploy\'{e}}, and the term \textit{espace de Stokes} is reserved for its image under this map.\\

In the monomial case, the total Stokes space can be used to recover the covering space of active exponents of $\mathscr{M}$.
\begin{proposition}
The map
\[ Sp: St_{Y}(\mathscr{M}) \to \partial \]
defines a covering of $\partial$. If $X$ is a Riemann surface, $Y$ is a single point, and all of $\mathscr{M}$'s exponential factors are monomial in some coordinate system, it is isomorphic to the covering space defined by $\mathscr{M}$'s irregular class.
\end{proposition}
\begin{proof}
For $r$ with denominator $q$, we see from \Cref{prop:ChExplicitCoords} that for a connection with a single exponential factor of slope $r$, $p : Ch_{Y, r}(\mathscr{M}) \to N_YX \setminus Y$ is the covering $\zeta \mapsto \zeta^q$. It follows from this that $Sp$ is a degree $q$ covering as well.
When $\mathscr{M}$ has multiple exponential factors, the discussion in \Cref{rmk:GetChCoords} implies that each $St_{Y, r}$ is a disjoint union of the above objects.

In the monomial case, \Cref{cor:ChExpFactorsConnComponents} establishes a $1$-to-$1$ correspondence between connected components of $\mathscr{M}$'s covering space of active exponents $I(\mathscr{M}) \to \partial$, and connected components of $St_{Y}(\mathscr{M}) \to \partial$. This correspondence preserves degree, since in both cases the degree of the covering is the denominator of the degree of the monomial.
\end{proof}

\section{The Stokes Legendrian}\label{sec:StokesLegendrian} 

In this section we prove \Cref{thm:MainTheorem}. We define the objects appearing in the theorem statement in \Cref{def:StokesLegendrian}, and then verify its properties. \Crefpart{thm:MainTheorem}{thm:pt:Contactomorphic} is given by \Cref{prop:MainTheoremContactomorphic}, \Crefpart{thm:MainTheorem}{thm:pt:DependsOnIrregType} by \Cref{prop:StokesLegExpFactorsConnComponents}, and \Crefpart{thm:MainTheorem}{thm:pt:Submersion} by \Cref{prop:AlmostFront}.\\
Throughout this section, we consider the case of a Riemann surface $X$ with a single marked point $Y$. The results obtained will also hold for surfaces with multiple marked points. $x$ will denote a local coordinate on $X$ vanishing at $Y$, which we identify with the bundle coordinate on $N_YX$. $\xi$ will denote the corresponding cotangent coordinate on $T^\ast N_YX$.

\subsection{Construction}\label{sec:MainConstruction}
We now set about extending the construction described in \Cref{def:EspaceDeStokes} to the ambient space $T^\ast N_YX$, thereby obtaining contact manifolds which the Stokes spaces will sit inside as Legendrians. For this section, we fix a single $\scrO_X(\ast Y)$-connection $(\mathscr{M}, \nabla)$, and simply denote $Ch'_{Y, r}(\mathscr{M}, \nabla)$ by $Ch'_{Y, r}$ and $St_{Y, r}(\mathscr{M}, \nabla)$ by $St_{Y, r}$.

Let $M$ be the open subset $x\xi \neq 0$ in $T^\ast N_Y X$; recall from \Crefpart{rmk:ChFacts}{rmk:pt:PrimedCh} that $M$ contains $Ch'_{Y, r}$. As the $\R_{>0}$-quotient producing $St_{Y, r}$ is not the standard cotangent dilation, the real $1$-form $\lambda_\R$ does not induce a contact structure on the quotient $M / \R_{>0}$.
Instead, we first note the following:
\begin{lemma}
$Ch'_{Y, r}$ is an exact Lagrangian in the real symplectic manifold $(M, \omega_\R)$, with primitive 
\[ f(x, \xi) = -\frac{1}{r}\Re(x\xi). \]
\end{lemma}
\begin{proof}
    After applying the observation in \Cref{rmk:GetChCoords}, computation in coordinates shows that $f_\C =-\frac{1}{r}x\xi$ is already a primitive for $\lambda_\C$ on $Ch'_{Y, r}$. Taking real parts gives the desired result.
\end{proof}

Thus, $Ch'_{Y, r}$ lifts to a Legendrian submanifold $\widetilde{Ch'}_{Y, r}$ of $(M \times \R_z, \ker \lambda_\R - dz)$.
\[ \widetilde{Ch'}_{Y, r} := \{(p, z) \in M \times \R : p \in Ch'_{Y, r}\text{ and }z = f(p)\}. \]
There is only one extension of the $\R_{>0}$-action $u_r$ on $M$ to $M \times \R$ for which $\widetilde{Ch'}_{Y, r}$ is conic. We denote this action by $\widetilde{u_r}$. In coordinates, for $r = p/q$, we have
\begin{equation}\label{eq:R+Action} \widetilde{u_r} : t \cdot (x, \xi, z) = (t^{-q}x, t^{p+q}\xi, t^pz).\end{equation}
We may then perform contact reduction with respect to $\widetilde{u_r}$ on $(M \times \R, \ker \lambda_\R - dz)$. 

\begin{definition}\label{def:StokesLegendrian}
    Let $r \in \Q_{>0}$. The \textbf{Stokes manifold of slope $r$}, denoted $C_r$, is the contact reduction of $(M \times \R, \ker \lambda_\R - dz)$ under the $\R_{>0}$-action $\widetilde{u_r}$. Given an $\scrO_X(\ast Y)$-connection $(\mathscr{M}, \nabla)$, the \textbf{Stokes Legendrian of slope $r$} associated to $(\mathscr{M}, \nabla)$, denoted $\Lambda_{Y, r}(\mathscr{M}, \nabla)$, is the Legendrian in $C_r$ corresponding to $\widetilde{Ch'}_{Y, r}(\mathscr{M}, \nabla)$.
\end{definition}
We identify $\Lambda_{Y, r}(\mathscr{M}, \nabla)$ with an embedded copy of $St_{Y, r}$.
It should be noted that in the literature, the term ``Stokes Legendrian'' is used to denote the Legendrian lift obtained by considering the Stokes diagram as a front. That is a distinct object from what we have constructed here.

We elaborate on the contact reduction step below, giving coordinate descriptions for $C_r$ and enabling an analogue of \Cref{prop:ChExplicitCoords} for $\Lambda_{Y, r}(\mathscr{M})$.
\begin{construction}\label{con:ContactReduction}
 We follow the recipe for contact reduction outlined in \autocite[\S~7.7]{Geiges}. 
 We define real coordinates on $M \times \R$ by expressing $x$ and $\xi$ in polar coordinates. We use $\rho_x = |x|$, $\theta_x = \arg x$, and likewise for $\rho_\xi$ and $\theta_\xi$.
 We may then replace the $1$-form $\lambda_\R - dz$ with $\rho_x^{r}(\lambda_\R - dz)$, which defines the same contact structure and is invariant under the $\R_{>0}$-action.
 The moment map $\mu : M \times \R \to \R$ for the $\R_{>0}$-action $\widetilde{u}_r$ is then
 \[ \mu(\rho_x, \theta_x, \rho_\xi, \theta_\xi, z) = -\rho_x^{r}(-q\rho_\xi\rho_x\cos(\theta_x + \theta_\xi) - pz) = -\rho_x^{r}(pf(x, \xi) - pz). \]
 $\mu^{-1}(0)$ is then precisely the graph of $f$ in $M \times \R$, and is therefore diffeomorphic to $M$. Moreover, under this identification, $\widetilde{Ch'}_{Y, r} \cap \mu^{-1}(0) = Ch'_{Y, r}$, and the $\R_{>0}$-action $\widetilde{u}_r$ on $\mu^{-1}(0)$ is identified with $u_r$ on $M$. However, the $1$-form has been modified by this process. $\rho_x^{r}(\lambda_\R - dz)$ restricts to $\rho_x^{r}(\lambda_\R - df)$ on $M$, which we denote by $\eta_r$.
 
 Thus, we could equivalently define $C_r$ to be the real $3$-manifold $M / \R_{>0}$ with contact structure induced by $\eta_r$. $St_{Y, r}$ also naturally embeds into $C_r$ as a Legendrian, which is our Stokes Legendrian $\Lambda_{Y, r}(\mathscr{M}, \nabla)$.

Using this identification, we may obtain a simpler expression for $C_r$ and its contact $1$-form. We begin by simplifying the expression for $\eta_r$, using $\psi = \theta_x+ \theta_\xi$.
 \begin{align*}
     \eta_r &= \rho_x^{r}(\lambda_\R - df)\\
     &= \rho_x^{r}\left[\rho_\xi\cos(\psi)d\rho_x - \rho_x \rho_\xi \sin(\psi)d\theta_x - d\left( -\frac{1}{r}\rho_x\rho_\xi \cos(\psi) \right)\right]\\
     &= \frac{(r+1)\rho_\xi\rho_{x}^r}{r}\cos(\psi)d\rho_x + \frac{\rho_{x}^{r+1}}{r}\cos(\psi)d\rho_\xi - \rho_x^{r+1}\rho_\xi\sin(\psi)d\theta_x - \frac{\rho_x^{r+1}\rho_\xi}{r}\sin(\psi)d\psi\\
     &= \frac{\cos(\psi)}{r}\left( (r+1)\rho_x^r\rho_\xi d\rho_x + \rho_x^{r+1}d\rho_\xi \right) - \frac{\rho_x^{r+1}\rho_\xi \sin(\psi)}{r}\left( rd\theta_x + d\psi\right).
 \end{align*}
We may then make the following change of coordinates on $M$: 
\[ a = \ln(\rho_x^{r+1}\rho_\xi),\,\psi = \theta_x + \theta_\xi,\,\theta = \theta_x,\,\rho_\xi \text{ unchanged}.\]
Note that all coordinates but $\rho_\xi$ are invariant under the $\R_{>0}$-action $u_r$. We then express $\rho_x^r(\lambda_\R - dz)$ in these coordinates, using that $d(e^a) = (r+1)\rho_x^r\rho_\xi d\rho_x + \rho_x^{r+1}d\rho_\xi$.
\begin{align*} 
\eta_r &= \frac{\cos(\psi)}{r}d(e^a) - \frac{e^a\sin(\psi)}{r}(d\psi + rd\theta)\\
&= \frac{e^a}{r}\left(\cos(\psi)\,da - \sin(\psi)(d\psi + rd\theta)\right)
\end{align*}
We can discard the factor $e^a / r$ without affecting the contact structure. Choosing $R \in \R_{>0}$ and identifying $C_r$ with a slice $\{\rho_\xi = R\}$ then yields the following simple description of our contact manifold:
\begin{equation}\label{eq:SimplestDescription} C_r \cong (S^1_\theta \times S^1_\psi \times \R_a, \ker \alpha_r), \,
 \alpha_r = \cos(\psi)da - \sin(\psi)(d\psi + rd\theta) \end{equation}
 We use $\xi_r$ to denote the hyperplane distribution $\ker \alpha_r$.
Keeping the complex coordinates $x, \xi$ on $M$, the quotient projection $M \to C_r$ then takes the form
\begin{equation}\label{eq:QuotientMap} \theta = \arg x, \psi = \arg x + \arg \xi, a = \ln |x^{r+1}\xi|. \end{equation}
These simpler expressions for $C_r$ will be the basis of many of our computations.
\end{construction}

We can now give the promised analogue of \Cref{prop:ChExplicitCoords} for $\Lambda_{Y, r}(\mathscr{M}, \nabla)$:
\begin{proposition}\label{prop:StokesLegExplicitCoords}
Let $X$ be a Riemann surface with one marked point $D$. Let $(\mathscr{M}, \nabla)$ be a rank $1$ $\scrO_X(\ast D)$-connection with exponential factor $u(x)x^{-m}$, with $u(x)$ holomorphic, $u(0) \neq 0$, and $m \in \Q_{>0}$, $m = p/q$. Then $\Lambda_{Y, r}(\mathscr{M}, \nabla)$ is empty for $r \neq m$, and $\Lambda_{Y, m}(\mathscr{M}, \nabla)$ is parametrized by $S^1_{\vartheta}$, under the map
\begin{equation}\label{eq:StokesLegParam}
\theta = q\vartheta, \psi = -p\vartheta + \arg(-mu(0)), a = \ln(m|u(0)|). 
\end{equation}
Equivalently, $\Lambda_{Y, m}(\mathscr{M}, \nabla)$ is the following subset of $C_r$:
\begin{equation}\label{eq:StokesLegExplicitCoords} \{(\theta, \psi, a) : m
\theta + \psi = \arg(-mu(0)) ,\, e^a = m|u(0)|\}. \end{equation}
(The above equation is required to hold only for one choice of value of $m\theta$, in case $m$ is not an integer.)
\end{proposition}
\begin{proof}
\Cref{prop:ChExplicitCoords} states that $Ch'_{D, r}(\mathscr{M}, \nabla)$ is parametrized as a complex submanifold of $M$ by $\C^\times_{\zeta}$ under the map $x = \zeta^q$, $\xi = -mu(0)\zeta^{-p-q}$.
As a real manifold, it is then parametrized by $S^1_{\vartheta} \times (\R_{>0})_{|\zeta|}$, letting $\vartheta = \arg \zeta$. \Cref{eq:StokesLegParam} then follows from taking the image of $Ch'_{D, r}(\mathscr{M}, \nabla)$ under the quotient map \Cref{eq:QuotientMap}.
\end{proof}

\subsection{Properties of the Stokes Legendrian}\label{sec:StokesLegProperties}

We immediately have some properties of the Stokes Legendrian $\Lambda_{Y, r}$ by inheritance from $Ch_{Y, r}'$; in particular, we can immediately prove the following: 
\begin{proposition}\label{prop:StokesLegExpFactorsConnComponents}
 $\Lambda_{Y, r}(\mathscr{M}, \nabla)$ is determined entirely by $\mathscr{M}$'s irregular class, and is nonempty precisely when $r$ is a slope of $\mathscr{M}$. If all of $\mathscr{M}$'s exponential factors are monomial, there is a 1-to-1 correspondence between connected components of $\Lambda_{Y, r}(\mathscr{M})$ and exponential factors of $\mathscr{M}$ with slope $r$.
\end{proposition}
\begin{proof}
    This property is inherited by $\Lambda_{Y, r}(\mathscr{M})$ from \Cref{cor:ChExpFactorsConnComponents}.
\end{proof}
This proposition also implies \Crefpart{thm:MainTheorem}{thm:pt:DependsOnIrregType}.

As smooth knots, the Stokes Legendrians are relatively simple to characterize:
\begin{proposition}
    Let $\mathscr{M}$ be a meromorphic connection, and fix $s = p/q$ a positive rational. Then $\Lambda_{Y, s}(\mathscr{M})$ is a link composed of $(p, q)$-torus knots.
\end{proposition}
\begin{proof}
    The correspondence of \Cref{prop:StokesLegExpFactorsConnComponents} sends each exponential factor to a curve of the form \Cref{eq:StokesLegParam}. Thus, $\Lambda_{Y, s}(\mathscr{M})$ is, in the coordinates of \Cref{con:ContactReduction}, a disjoint union of $(p, q)$-torus knots, each in a torus of the form $\{a = const.\}$. 
\end{proof}

\subsubsection{Recovering a Stokes diagram}
We now prove \Crefpart{thm:MainTheorem}{thm:pt:Submersion}, showing that we can, in the monomial case, recover a Stokes diagram from the Stokes Legendrian.
\begin{proposition}\label{prop:AlmostFront}
    Let $(X, D)$ be a Riemann surface with marked points, $(\mathscr{M}, \nabla)$ an $\scrO_X(\ast D)$-connection, and $r \in \Q_{>0}$.
    There exists a submersion with noncompact Legendrian fibers $\pi_r : C_r \to \partial \times \R$ so that, if the exponential factors of $(\mathscr{M}, \nabla)$ are all monomials of degree $s$, $\pi_s(\Lambda_{Y, s}(\mathscr{M}, \nabla))$ is a Stokes diagram for $(\mathscr{M}, \nabla)$.
\end{proposition}
\begin{proof}
We seek, for each $r \in \Q_{>0}$, a submersion $\pi_r : C_r \to S^1_\theta \times \R_z$ with Legendrian fibers. We claim that the following map is the one we desire (expressed in the coordinates of \Cref{con:ContactReduction}):
\[ \pi_r(\theta, \psi, a) = \left(\theta, -\frac{e^a}{r}\cos(\psi)\right).\]
This is derived from the map $(Sp, S\Theta)$ appearing in \Cref{def:EspaceDeStokes}, which was also considered in \autocite{Sabbahlong}. Specifically, when restricted to $\Lambda_{Y, r}(\mathscr{M}, \nabla)$, $\pi_r = (Sp, -\frac{e^a}{r}\cos(S\Theta))$.

In the above coordinates, the derivative of $\pi_r$ is the matrix
\[ \begin{bmatrix} 1 & 0 \\ 0 & \frac{e^a}{r}\sin(\psi) \\ 0 & -\frac{e^a}{r}\cos(\psi) \end{bmatrix}. \]
Since $\sin(\psi)$ and $\cos(\psi)$ do not vanish simultaneously, this matrix always has a nonzero $2\times2$ minor, and therefore $d\pi_r$ is surjective on fibers.
To show that $\pi_r$ has Legendrian fibers, recall from \Cref{eq:SimplestDescription} that the contact structure on $C_r$ is given by the $1$-form
\begin{equation}\label{eq:ContactFormIsNice}
    \alpha_r = \frac{1}{e^a}\left( d(\cos(\psi)e^a) - re^a\sin(\psi)d\theta\right). 
\end{equation}
Fixing a fiber of $\pi_r$ corresponds to fixing the values of $e^a\cos(\psi)$ and $\theta$; thus, $\alpha_r$ vanishes when restricted to fibers of $\pi_r$, and the fibers of $\pi_r$ are Legendrians in $C_r$.

We now must establish that in the case where the exponential factors of $(\mathscr{M}, \nabla)$ are all monomials of degree $s$, $\pi_s(\Lambda_{Y, s}(\mathscr{M}, \nabla))$ is a Stokes diagram. 
We use \Cref{prop:StokesLegExpFactorsConnComponents} and the coordinate description in \Cref{eq:StokesLegParam}. Let $s = p/q$; if $\phi(x) = u x^{-s}$ is an exponential factor of $(\mathscr{M}, \nabla)$, then it corresponds to the following connected component of $\Lambda_{Y, s}(\mathscr{M}, \nabla)$:
\[ \{(\theta, \psi, a) : \psi + s\theta = \arg(-su), e^a = s|u|\text{ for some choice of $s\theta \in S^1$}\}. \]
This connected component's image under $\pi_s$ is
\[ \left\{ (\theta, z) : z = -\frac{s|u|}{s}\cos(\arg(-su) - s\theta)\right\}, \]
where we interpret $\cos(\arg(-su) - s\theta)$ as a multivalued function.\\
So, this is cut out by the equation $z = -|u|\cos(\pi + \arg(u) -s\theta) = |u|\cos(\arg(u) - s\theta)$, which is precisely $z = \Re(\phi(e^{i\theta}))$. We apply \Cref{lem:BuildStokesDiagram} to obtain the result.
\end{proof}

The best possible result would be that $(C_r, \pi_r)$ is isomorphic to $(T^\infty S, \pi)$, with $S$ a real $2$-manifold and $\pi : T^\infty S \to S$ the natural projection. This, unfortunately, cannot be true, since $\pi_r$ is not a fibration. A generic fiber is connected, while a fiber above a point of the form $(\theta, 0)$ is disconnected. We do still recover some notion of unique lifting:

\begin{proposition}\label{prop:QuasiFrontProj}
    Fix $r \in \Q_{>0}$. Given an immersed curve $\gamma$ in $\partial \times \R$ which is a disjoint union of graphs over $\partial$ intersecting $\partial \times \{0\}$ transversally, there exists a unique Legendrian lift $\tilde{\gamma} \subset C_r$ of $\gamma$ along $\pi_r$.
\end{proposition}
\begin{proof}
The condition on $\gamma$ implies that it is a union of curves of the form $(\theta, f(\theta))$, with $f'(\theta)$ and $f(\theta)$ not vanishing simultaneously. Restricting to the case of a single embedded curve, we then seek a parametrized curve $\widetilde{\gamma} = \{(\theta, \psi(\theta), a(\theta))\}$ in $C_r$ which is Legendrian and projects onto $\gamma$.

That $\pi_r(\widetilde{\gamma}) = \gamma$ means that we require
\[ e^{a(\theta)}\cos(\psi(\theta)) = -rf(\theta). \]
We now work with the requirement that $\widetilde{\gamma}$ be a Legendrian, using the expression for $\alpha_r$ in \Cref{eq:ContactFormIsNice}:
\begin{align*} \alpha_r|_{\tilde{\gamma}} &=\frac{1}{e^{a(\theta)}} d(-rf(\theta)) - re^{a(\theta)}\sin(\psi(\theta))d\theta\\
&= -\frac{r}{e^{a(\theta)}}\left(f'(\theta) + e^{a(\theta)}\sin(\psi(\theta))\right) d\theta
\end{align*}
Thus, $\alpha_r|_{\tilde{\gamma}} = 0$ implies that
\[ e^{a(\theta)}\sin(\psi(\theta)) = -f'(\theta). \]
This then forces
\[ (e^{a(\theta)})^2 = r^2(f(\theta))^2 + (f'(\theta))^2\]
which uniquely determines $a(\theta)$.\\

As for $\psi$, we then have the relation
\[ \cos(\psi(\theta)) = -\frac{rf(\theta)}{e^{a(\theta)}},\]
which determines $\psi$ up to a sign, and
\[ \sin(\psi(\theta)) = -\frac{f'(\theta)}{e^{a(\theta)}}, \]
which forces a choice of sign.
\end{proof}

\subsubsection{Contact geometric properties of $C_r$.}

In this section, we show that for all $r$, $C_r$ is contactomorphic to $T^\infty (\partial \times \R)$ with its standard contact structure, proving \Crefpart{thm:MainTheorem}{thm:pt:Contactomorphic}.

\begin{proposition}\label{prop:MainTheoremContactomorphic}
    Fix $r \in \Q_{>0}$. Let $\xi_{std}$ denote the contact structure on $C = S^1_\theta \times S^1_\psi \times \R_a$ obtained by identifying $C$ with $T^\infty(S^1_\theta \times \R_a)$. Following pullback by the orientation-reversing diffeomorphism \[\phi(\theta, \psi, a) = (\theta, -\psi, a),\]
    $\xi_{std}$ is isotopic to the contact structure $\xi_r$.
\end{proposition}

\begin{proof}
In this setup, $\xi_{std}$ is given by $\ker \beta$, with
\[ \beta = \cos(\psi)da + \sin(\psi)d\theta. \]
First, a quick computation shows that $\xi_{std}$ and $C_r$'s contact structure $\xi_r$ are oppositely oriented. To remove this obstruction, we pull back $\xi_{std}$ by $\phi$, obtaining the contact structure $\overline{\xi_{std}}$ with contact form
\[ \overline{\beta} := \cos(\psi)da - \sin(\psi)d\theta. \]
We then proceed using the theory of convex surfaces. We show that the horizontal torus $\Sigma = \{ a = 0\}$ in $\mathbb T^2_{\theta, \psi} \times \R_a$ is convex for both of the contact structures $\xi_r, \overline{\xi_{std}}$, and that their characteristic foliations are divided by the same set. We then apply Giroux's flexibility theorem, which we state below:

\begin{theorem}\autocite{GirouxConvexSurfaces}
    Let $\Sigma$ be a closed orientable surface, and $i : \Sigma \to M$ an embedding of $\Sigma$ into a contact manifold $(M, \xi)$ as a convex surface. Fix a dividing set $\Gamma$ of the characteristic foliation $(i(\Sigma))_\xi$ and a contact vector field $V$ transverse to $\Sigma$. Let $\mathcal{F}$ be another singular foliation on $i(\Sigma)$ divided by $\Gamma$.\\
    There is an isotopy $\phi_s : \Sigma \to M$ with $\phi_0 = i$, $(\phi_1(\Sigma))_\xi = \mathcal{F}$, $\phi_s$ fixed on $\Gamma$, and $\phi_s(\Sigma)$ transverse to $V$ for all $s$.
\end{theorem}

First, for both $\xi_r$ and $\overline{\xi_{std}}$, $V = \partial_a$ is a contact vector field, since both contact forms $\alpha_r$ and $\overline{\beta}$ are of the form $u da + \gamma$ with $u : \Sigma \to \R$ and $\gamma \in \Omega^1(\Sigma)$.\\
Thus, the torus $\Sigma = \{ a = 0\} \subset \mathbb T^2 \times \R_a$ is convex in both contact structures, and their characteristic foliations share the dividing set
\[ \Gamma := \{ x : V_x \in \xi_x\} = \{(\theta, \psi, a) : a=0, \cos(\psi) = 0\}. \] 

Applying Giroux's flexibility theorem, there is an embedding $\phi_1 : \mathbb T^2 \to \mathbb T_{\theta, \psi}^2 \times \R_a$ isotopic to the embedding $\phi_0 : \mathbb T^2 \to \mathbb T_{\theta, \psi}^2 \times \R$ so that $(\phi_1(\mathbb T^2))_{\xi_r} = (\Sigma)_{\overline{\xi_{std}}}$; since $V$ is still transverse to this embedded submanifold, we may choose new coordinates on $C_r$ so that $\phi_1$ embeds $\mathbb T^2$ as $\mathbb T^2 \times \{0\}$, and the contact structure $\xi_r$ remains vertically invariant.
The conclusion then follows from the following theorem, also due to Giroux:
\begin{theorem}\autocite[\S~II,~Prop.~2.2(a)]{GirouxConvexSurfaces}
    Let $\Sigma$ be a closed orientable surface, and fix an orientation on $\Sigma \times \R$. Two vertically invariant, positively oriented contact structures $\xi_1$, $\xi_2$ on $\Sigma \times \R$ which induce the same characteristic foliation on $\Sigma \times \{0\}$ are isotopic. \qedhere
\end{theorem} 
\end{proof}

For a more constructive approach to the same result, we note that the $1$-forms $\lambda_t = (1-t)\alpha_r + t\overline{\beta}$ are all contact. Using Moser's trick, we find that the time-dependent vector field $X_s$ generating a potential isotopy is
\[ X_s = \frac{\sin(\psi)}{rs-s-r}\left( \cos(\psi)\partial_\theta - (r-1)\cos(\psi)\partial_{\psi} + \sin(\psi)\partial_a \right). \] 

\begin{example}[$r$=1]
    When $r = 1$, this vector field becomes significantly simpler to integrate, and we may find an explicit isotopy from $\xi_1$ to $\overline{\xi_{std}}$:
    \[ h_s(\theta, \psi, a) = \left(\theta - s\sin(\psi)\cos(\psi), \psi, a - s\sin^2(\psi)\right) \]
    Composing $h_1$ with the orientation-reversing $\phi$ from \Cref{prop:MainTheoremContactomorphic} gives an explicit contactomorphism $f : C_1 \to T^\infty(S^1 \times \R)$:
    \[ f(\theta, \psi, a) = \left(\theta + \sin(\psi)\cos(\psi), -\psi, a - \sin^2(\psi) \right) \]

    Now consider the set of exponential factors $\Phi = \{t^{-1}, -t^{-1}\}$; its Stokes diagram is depicted in \Cref{fig:ExStokesDiagrams}. If $\mathscr{M}$ is a connection with these exponential factors, the Stokes Legendrian $\Lambda_1(\mathscr{M})$ is the following link in $C_1$:
    \[ \{\psi = \pi - \theta, a = 0\} \cup \{ \psi = -\theta, a=0\}. \]
    Its image under $f$ in $T^\infty(S^1 \times \R)$ is then the disjoint union of the following two parametrized curves:
    \[ \left( \theta + \sin(\pi- \theta)\cos(\pi-\theta), \theta - \pi, -\sin^2(\theta - \pi) \right), \quad\theta \in [0, 2\pi]\]
    \[ \left( \theta + \sin(- \theta)\cos(-\theta), \theta, -\sin^2(\theta) \right), \quad\theta \in [0, 2\pi]\]
    Utilizing the standard front projection $\pi(\theta, \psi, a) = (\theta, a)$ on $T^\infty(S^1 \times \R)$, we can view the front diagram of this link, which is pictured below. (Note that the two components have the same image, and are distinguished by opposite coorientations.)
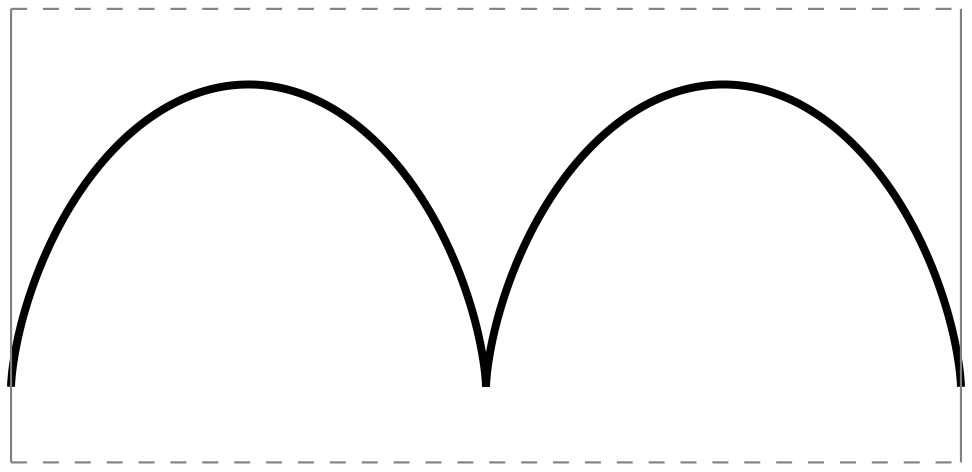
\begin{figure}[h]
\centering
\begin{tikzpicture}[scale=1, line width=1.5pt]
    \draw[smooth, tension=0.5, color=black] plot[variable=\t, domain=0:360, samples=200]
    ({(\t * pi) / 180 - sin(\t)*cos(\t)}, {2*(sin(\t))^2});
    \draw[gray, thin] (0,-0.5) -- (0, 2.5);
    \draw[gray, thin] (2*pi,-0.5) -- (2*pi, 2.5);
    \draw[gray, thin, dashed] (0,2.5) -- (2*pi, 2.5);
    \draw[gray, thin, dashed] (0,-0.5) -- (2*pi, -0.5);
\end{tikzpicture}
\caption{The front diagram of $\Lambda_1(\mathscr{M})$ as it sits inside $T^\infty(S^1 \times \R)$.}
\end{figure}
\end{example}

\printbibliography

\end{document}